\documentclass[12pt,reqno]{amsart}
\usepackage[T1]{fontenc}
\usepackage[british]{babel}
\usepackage{lmodern}
\usepackage{amssymb,mathtools,mathrsfs}
\usepackage{enumerate,graphicx,titletoc,xcolor,trimclip}
\definecolor{darkblue}{rgb}{0.0, 0.0, 0.55}
\definecolor{bordeaux}{rgb}{0.34, 0.01, 0.1}
\usepackage[colorlinks,linkcolor=bordeaux,citecolor=darkblue,urlcolor=black,hypertexnames=true]{hyperref}
\usepackage[margin=2.5cm]{geometry}

\newtheorem{theorem}{Theorem}[section]
\newtheorem{proposition}[theorem]{Proposition}
\newtheorem{lemma}[theorem]{Lemma}
\newtheorem{corollary}[theorem]{Corollary}
\theoremstyle{remark}
\newtheorem{remark}[theorem]{Remark}
\newtheorem{example}[theorem]{Example}

\newcommand{\C}{\mathbb C}
\newcommand{\N}{\mathbb N}
\newcommand{\alg}{\mathfrak{A}}
\newcommand{\free}{\mathfrak{F}}

\makeatletter
\def\moverlay{\mathpalette\mov@rlay}
\def\mov@rlay#1#2{\leavevmode\vtop{%
  \baselineskip\z@skip \lineskiplimit-\maxdimen
  \ialign{\hfil$#1##$\hfil\cr#2\crcr}}}
\makeatother
\newcommand{\lfre}{{<}}
\newcommand{\rfre}{{>}}
\newcommand{\lfree}{\moverlay{(\cr<}}
\newcommand{\rfree}{\moverlay{)\cr>}}
\newcommand{\px}[1]{\C\lfre #1\rfre}
\newcommand{\rx}[1]{\C\lfree #1\rfree}

\newsavebox{\dashtobox}
\DeclareRobustCommand{\dashto}{\mathrel{\mathpalette\dashtoaux\relax}}
\newcommand*{\dashtoaux}[2]{%
  \sbox{\dashtobox}{\mathsurround=0pt$#1\to$}%
  \hbox to \wd\dashtobox{%
    \clipbox{0pt 0pt {.80\width} 0pt}{\usebox{\dashtobox}}\hfil
    \clipbox{{.29\width} 0pt {.57\width} 0pt}{\usebox{\dashtobox}}\hfil
    \trimbox{0pt 1em 1em 1em}{%
      \clipbox{{.52\width} -1em -1em -1em}{\usebox{\dashtobox}}}}}
\DeclareRobustCommand{\longdashto}{%
  \mathrel{\mathpalette\longdashtoaux\relax}}
\newcommand*{\longdashtoaux}[2]{%
  \sbox{\dashtobox}{\mathsurround=0pt$#1\longrightarrow$}%
  \hbox to \wd\dashtobox{%
    \clipbox{0pt 0pt {.87\width} 0pt}{\usebox{\dashtobox}}\hfil
    \def\dashpiece{%
      \clipbox{{.20\width} 0pt {.72\width} 0pt}%
        {\usebox{\dashtobox}}\hfil}%
    \dashpiece\dashpiece\dashpiece\dashpiece
    \trimbox{0pt 1em 1em 1em}{%
      \clipbox{{.70\width} -1em -1em -1em}{\usebox{\dashtobox}}}}}

\DeclareMathOperator{\dom}{dom}
\DeclareMathOperator{\flip}{flip}
\DeclareMathOperator{\Cent}{Cent}
\DeclareMathOperator{\tr}{tr}

\DeclareMathOperator{\UD}{UD}
\newcommand{\h}{\hbar}
\newcommand{\sd}{{\rm sd}}
\newcommand{\Ger}{{\mathbf{G}}}

\renewcommand{\d}{{\rm d}}
\newcommand{\A}{\mathbb A}

\title{Eigenvalues of noncommutative rational functions}

\author[Jurij Vol\v{c}i\v{c}]{Jurij Vol\v{c}i\v{c}}
\address{Department of Mathematics, University of Auckland, New Zealand}
\email{jurij.volcic@auckland.ac.nz}
\thanks{J.V. was supported by the Marsden Fund MFP-UOA2528 from Government funding, administered by the Royal Society Te Ap\=arangi, and the New Staff grant 3734441 by the Faculty of Science, the University of Auckland. This work was supported in part by a grant of access to OpenAI models through the ChatGPT for Academic Researchers programme.}

\date{\today}

\begin{document}

\begin{abstract}
Let $r$ be a nonconstant noncommutative rational function. 
For almost all $n$, the Zariski closure of its image on tuples of complex $n\times n$ matrices has dimension at least $n^2-1$, 
and any $n-1$ eigenvalues of a generic evaluation are algebraically independent.  
As a consequence, the nonscalar subfields of a free skew field are precisely the function fields of algebraic curves of genus zero or one. 
Next, noncommutative rational functions with a persistent eigenvalue relation are characterised, and each such relation is one of the three types: tracial, determinantal or elliptic. 
In particular, a nonconstant noncommutative polynomial has a persistent eigenvalue relation precisely when it is a univariate polynomial in a sum of additive commutators in the free algebra. 
Lastly, an analogue of Bertini's irreducibility theorem shows that the degree of the centraliser of $r$ gives the number of irreducible components of general eigenlevel sets of $r$.
\end{abstract}

\maketitle


\section{Introduction}

A \emph{noncommutative rational function} $r$ is given by a formal rational expression in noncommuting variables, e.g.,
$$\Big(x_2^{-1}\big(x_2x_1-x_2^{-1}x_1^{-1}x_2\big)^{-1}-3+x_1^2\Big)^{-1}-(x_1x_2x_1x_2+2x_1)^{-1},$$
which can be naturally evaluated on tuples of complex $n\times n$ matrices (whenever all the inverses exist), for  arbitrarily large $n$. When no inverses are present, $r$ is a \emph{noncommutative polynomial}.
This paper investigates the size of the image of $r$ on large matrices.

The matricial image of a noncommutative polynomial or rational function $r$ has long been an object of study in noncommutative ring theory. 
For a fixed $n$, the image of $r$ is a constructible subset of $\C^{n\times n}$, though not necessarily closed, as the example $r=x_1^2$ shows.
It can also be small: 
for every $n$, there are nontrivial polynomial and rational identities, as well as central polynomials that take only scalar values without vanishing identically \cite{Rowen}.
For multilinear polynomials, the L'vov--Kaplansky conjecture predicts that the matricial image is a linear subspace.
Over $\C$, the four possibilities are zero, the scalar matrices, the trace-zero matrices and all matrices; 
for arbitrary polynomials, \cite[Theorem~4.5]{BK} determines which of these spaces occurs as the linear span of the image.
The L'vov--Kaplansky conjecture was proved for $n=2$, and the possible image closures for $n=3$ have been classified \cite{KMR,KMR3}. The conjecture also holds in all sizes for cubic multilinear polynomials \cite{Vitas}, and multilinear polynomials of any fixed degree and sufficiently large $n$ \cite{Vitas2}. 
Beyond the multilinear case, \cite{Spenko} investigates density of images and considers polynomials whose values lie in finitely many similarity classes up to scaling, as well as those whose image is the complement of a hypersurface. 
For a survey, see \cite{KMRY}.

Among rational functions, words in the variables and their inverses are a well-studied class; every nontrivial word map on $\mathrm{SL}_n(\C)$ is dominant \cite{Borel}. 
For general rational functions, spectral constraints have been considered. 
At a generic $n\times n$ tuple, a rational function cannot have both trace zero and determinant one \cite{RY}. Yet for each $n\ge3$, there is a nonzero rational function $r$ such that both $r$ and $r^{-1}$ have trace zero at a generic tuple of that size \cite{Haile}. 

In this paper, we fix $r$ and let the matrix size grow. 
This is the usual setting of free analysis \cite{Tay,KVVbook,AM,KS}, which more generally studies noncommutative functions whose matrix evaluations respect direct sums and simultaneous similarities. 
The spectra of noncommutative rational functions across all matrix sizes play a role in the spectral theory of noncommutative function algebras \cite{SS}, factorisation problems on noncommutative Hardy spaces \cite{JMS,KumarSampat}, and noncommutative Clark theory \cite{JMSClark}.
The same dimension-free perspective underlies the random matrix models of free probability \cite{Voi}, where the spectra of
rational functions in free random variables have been studied extensively \cite{HMS,MSY,Collins,ACSY}. 

This paper tackles the following natural question: what is the dimension of the image of $r$ on $n\times n$ matrices for large $n$, and what kind of size-persistent constraints can the image satisfy? 
The image of $r$ is invariant under conjugation by invertible matrices. For a matrix with distinct eigenvalues, the eigenvalues determine its conjugacy class, which has dimension $n^2-n$. Thus, once the generic spectrum is simple, the dimension of the image is determined by how many of the generic eigenvalues are algebraically independent.

\subsection{Main results}

Let $m\ge 2$. Throughout the paper, let $\alg=\px{x_1,\ldots,x_m}$ be the free $\C$-algebra of noncommutative polynomials, and let $\free=\rx{x_1,\ldots,x_m}$ be its universal skew field of fractions \cite[Chapter 7]{Cohn}, the \emph{free skew field} of noncommutative rational functions. 
For almost all $n$,
\footnote{
Throughout, a property holds \emph{for almost all $n$} if
it holds for all but finitely many natural numbers $n$.
}
evaluation of $r\in\free$ at matrix tuples gives a rational map
$$r_n:(\C^{n\times n})^m\longdashto\C^{n\times n}.$$
The domain $\dom_n r$ of $r$ in size $n$ consists of the tuples at which some rational expression representing $r$ is defined. 
Let $\Xi^{(n)}=(\Xi^{(n)}_1,\ldots,\Xi^{(n)}_m)$ be the tuple of generic $n\times n$ matrices. 
The transcendence degree over $\C$ of the field generated by the eigenvalues of $r(\Xi^{(n)})$ is denoted $\sd_n(r)$ and is called the \emph{spectral dimension} of $r$ in size $n$. We take the eigenvalues in the algebraic
closure of the rational function field in the entries of $\Xi^{(n)}$. Their elementary symmetric functions generate a subfield of the same transcendence degree. 

For a nonconstant $r$, a generic evaluation has $n$ distinct nonzero eigenvalues for almost all $n$
\cite[Theorem~2.8]{BV}. 
For nonconstant polynomials, \cite[Proposition~6]{RVish} shows that $n-\sd_n(r)$ is bounded. Our main result shows that for every nonconstant rational function, this difference eventually stabilises at zero or one.

\begin{theorem}\label{thm:main}
Let $r\in\free\setminus\C$. Then either $\sd_n(r)=n$ for almost all $n$ or $\sd_n(r)=n-1$ for almost all $n$.
\end{theorem}

In particular, $\dim\overline{r_n(\dom_n r)}\ge n^2-1$ for almost all $n$ (the closure is the same in Euclidean or Zariski topology); 
in these sizes, any $n-1$ of the generic eigenvalues are algebraically independent by Proposition~\ref{prop:monodromy}. 
For example, the image of the additive commutator $x_1x_2-x_2x_1$ is the trace-zero hyperplane and the image of the
multiplicative commutator $x_1x_2x_1^{-1}x_2^{-1}$ is the determinant-one hypersurface. Their generic eigenvalues therefore have sum zero and product one, respectively.

The lower bound in Theorem~\ref{thm:main} can fail for uniformly analytic noncommutative functions. For example,
\cite[Theorem~7.3]{KVVlocal} constructs a nonconstant uniformly analytic noncommutative function $f$ satisfying $f^2=0$
on a neighbourhood of a nonscalar matrix tuple and its direct sums. Every evaluation of such $f$ on this domain then has spectrum $\{0\}$, in arbitrarily large sizes.

An important consequence of Theorem~\ref{thm:main} is the characterisation of commutative subfields of $\free$. Every subfield of $\free$ strictly containing $\C$ is the function field of an algebraic curve by \cite[Corollaire~2]{C78} and
\cite[Theorem~11.6]{Sch}. Genus zero occurs already for $\C(x_1)$, and every curve of genus one occurs by \cite[Corollary~5.3]{DV}. The spectral dimension bound rules out all higher genera.

\begin{corollary}\label{cor:curves}
Let $\mathscr{C}$ be a smooth algebraic curve over $\C$. Its function field embeds into $\free$ if and only if the genus of $\mathscr{C}$ is at most one.
\end{corollary}

\begin{proof}
The backward implication holds by \cite[Corollary~5.3]{DV}.
For the forward implication, let $K\subset\free$ be isomorphic to the function field of a curve of genus $g$. If $r\in K\setminus\C$, then $\sd_n(r)\le n-g$ for almost all $n$ by \cite[Proposition~5.5]{DV}. Theorem~\ref{thm:main} gives $n-1\le \sd_n(r)$ in these sizes, so $g\le1$.
\end{proof}

We say that $r$ admits a \emph{persistent eigenvalue relation} if $\sd_n(r)=n-1$ for almost all $n$. As in the two commutator examples above, a single group law accounts for the relation in all these sizes.

\begin{corollary}\label{cor:group}
If $r\in\free\setminus\C$ has a persistent eigenvalue relation, 
there exist a connected one-dimensional algebraic group $\mathscr G$ 
and a nonconstant $\mathscr G$-valued algebraic function $f$ of one variable such that, 
for almost all $n$ and a general $X\in\operatorname{dom}_n r$, 
the eigenvalues $\lambda_1,\ldots,\lambda_n$ of $r(X)$ satisfy
$$f(\lambda_1)+\cdots+f(\lambda_n)=0_{\mathscr G}$$
for a suitable choice of the values of $f$.
\end{corollary}

Here, an algebraic function is understood in the possibly multivalued sense, represented by a regular map from an irreducible finite cover of a nonempty Zariski open subset of $\A^1$ to $\mathscr G$. 
Over $\C$, the connected one-dimensional algebraic groups are the additive group $\C$, the multiplicative group $\C^\times$, and elliptic curves \cite[IV, Theorem~1.6]{SilAdv}. 
All occur in Corollary~\ref{cor:group}. Sums of additive commutators give the additive case, and products of multiplicative commutators give the multiplicative case. The elliptic case occurs when $r$ commutes with
some $s\in\free$ satisfying $s^2=p(r)$ for a cubic polynomial $p$ with simple roots (see \cite[Corollary~5.3]{DV} for explicit examples).

Theorem~\ref{thm:classification} gives a more detailed description of the rational functions satisfying each type of relation. For polynomials, only the additive case occurs. In fact, every nonconstant polynomial with a persistent eigenvalue
relation is a univariate polynomial in a sum of additive commutators in $\alg$ (Corollary~\ref{cor:polynomial-classification}).

Finally, we investigate the behaviour of a single eigenvalue $\lambda$. 
The tuples $X$ for which $r(X)$ has eigenvalue $\lambda$ form the \emph{eigenlevel set} for $r$ at $\lambda$. 
In large sizes, the number of irreducible components of a general eigenlevel set equals the degree of the centraliser of $r$
over $\C(r)$ (Theorem~\ref{thm:bertini}). The same affine parametrisation that gives this analogue of Bertini's irreducibility theorem also characterises the equality $\Cent(r)=\C(r)$ in terms of a single matrix evaluation over $\C(t)$.

\begin{theorem}\label{thm:eigenvalue}
Let $r\in\free\setminus\C$. The following are equivalent:
\begin{enumerate}[(a)]
\item the centraliser of $r$ in $\free$ is $\C(r)$;
\item for some $n$,
there is a tuple $X(t)\in(\C(t)^{n\times n})^m$ in the domain of $r$ for
which $t$ is a simple eigenvalue of $r(X(t))$. 
\end{enumerate}
\end{theorem}

\subsection{Reader's guide}

Section~\ref{sec:pre} recalls known facts about noncommutative rational functions and their matrix evaluations, and introduces conormal spaces to measure the codimension of the image of $r$. 
In Section~\ref{sec:glue}, we show that the monodromy group of the generic eigenvalues is the full symmetric group and use this symmetry to bound the codimension along an infinite sequence of sizes.
Section~\ref{sec:lift} shows that the codimension stabilises at an integer $c$ and constructs $c$ linearly independent conormal elements in the free skew field.
Section~\ref{sec:symbol} uses a deformation of a differential rational field to show that any two conormal elements are linearly dependent. Thus $c\le1$, which proves Theorem~\ref{thm:main}.

Section~\ref{sec:equations} classifies the persistent eigenvalue relations and derives the group law of Corollary~\ref{cor:group}.
Section~\ref{sec:bertini} uses the centraliser of $r$ to describe the components of a general eigenlevel set and prove Theorem~\ref{thm:eigenvalue}.

\subsection{AI use declaration}

The author used OpenAI's ChatGPT (models Astra 6.1, 6.2, 6.3) 
considerably during the preparation of this manuscript. 
Models were used to draft initial proof arguments pursuing the statements formulated by the author. 
This was generally done following the author's strategies; a significant exception is the use of the deformed differential field in Section \ref{sec:symbol}, which was not originally anticipated by the author. 
Models were also used to check the final proofs, improve the exposition and assist with the literature search. 
The author takes full responsibility for correctness and originality of the results and proofs, and for the
accuracy of the bibliographic information.

\section{Preliminaries}\label{sec:pre}

After establishing notation, the first two subsections review standard facts about noncommutative rational functions used throughout the paper. 
Next, to bound the codimension of the image of $r_n$, we consider linear functionals that vanish on the image of its differential at a general
tuple; the last two subsections introduce spaces of these functionals in a fixed size, 
and elements in $\free$ that satisfy the same formal equations.

Throughout the paper, the base field is $\C$.\footnote{
The conclusions also hold over algebraically closed fields of characteristic zero.
Working over $\C$ allows us to use holomorphic eigenvalue branches and their
continuations along paths. A careful examination of the proofs shows that the ``for almost all $n$'' statements come with effective (albeit very crude) bounds in terms of the complexity of $r$. 
One can then apply the Lefschetz principle to the intermediate statements in fixed matrix size.}
All rings and skew fields (i.e., division rings) are unital $\C$-algebras, and all ring
homomorphisms are $\C$-linear and unital. Unmarked tensor products and
dimensions are over $\C$. The dashed arrow
$\dashto$ denotes a partially defined rational map. A general $m$-tuple of $n\times n$ matrices belongs to a
suitable dense Zariski open subset of the affine space $(\C^{n\times n})^m$. 
For brevity, an $m$-tuple of $n\times n$ matrices is simply referred to as a tuple of size $n$.

Matrix operations on tuples are understood componentwise: for
$A\in\C^{a\times a}$, $B\in\C^{b\times b}$ and $H\in(\C^{a\times b})^m$
we write $AHB=(AH_1B,\ldots,AH_mB)$. For $X\in(\C^{a\times a})^m$
and $Y\in(\C^{b\times b})^m$, their direct sum is the block-diagonal tuple
$$X\oplus Y=(X_1\oplus Y_1,\ldots,X_m\oplus Y_m)\in \big(\C^{(a+b)\times(a+b)}\big)^m.$$

\subsection{Free skew field and centralisers}

The free skew field $\free$ is the universal skew field of fractions of $\alg$ in the following sense \cite[Section 7.2]{Cohn}: $\free$ is generated by $\alg$ as a skew field, and if a square matrix over $\alg$ is invertible under an evaluation in some skew field, then it is invertible in $\free$. We think of elements of $\free$ as given by formal rational expressions in $x_1,\dots,x_m$.

Since $m\ge2$, the centre of $\free$ is $\C$ \cite[Corollary 7.9.7]{Cohn}. If $r\in\free\setminus\C$, the centraliser $\Cent(r)$
of $r$ in $\free$ is a finitely generated commutative field of transcendence degree one over $\C$ by \cite[Corollaire~2]{C78} and \cite[Theorem~11.6]{Sch}. It is thus the function field of a smooth
projective curve \cite[Corollary 6.12]{Har}, which we denote $\mathscr C_r$, and $\Cent(r)=\C(r,s)$ for some $s\in\Cent(r)$ algebraic over $\C(r)$.

Throughout the rest of the paper, $r\in\free\setminus\C$ is fixed.

\subsection{Matrix evaluations}

Each formal rational expression representing $r$ has
Zariski open domain in size $n$, nonempty for almost all $n$ \cite[Remark~2.3]{KVV09}. 
The evaluations of such expressions agree on overlaps \cite{Ami,KVV}, and define a regular map
$r_n:\dom_n r\to\C^{n\times n}$ on the union of these open sets. 
For a fixed expression, each nonempty domain is dense in $\dom_n r$. 
We may therefore use one expression for calculations at general or generic tuples (and, for the purposes of a matricial map, simply reuse $r$ to denote the expression). 
When evaluating block tuples, we work on the domain of a common expression for the diagonal blocks. There, evaluation respects direct sums, simultaneous conjugation and upper triangular block decompositions \cite{KVV}. 

Since $m\ge2$, the central
localisation of the algebra generated by the generic matrices $\Xi^{(n)}_1,\dots, \Xi^{(n)}_m$ is a division
algebra of degree $n$, denoted $\UD_{m,n}$. It splits over the field of the matrix entries of $\Xi^{(n)}$
\cite[Section 3.2]{Rowen}. 
Note that $\dom_n r\neq\emptyset$ if and only if $r(\Xi^{(n)})$ is a well-defined element of $\UD_{m,n}$.

Let $\mathscr{O}_n\subseteq\dom_n r$ denote the Zariski open subset
where $r_n$ has $n$ distinct eigenvalues. Since $r\in\free\setminus\C$, the set $\mathscr{O}_n$ is dense in $(\C^{n\times n})^m$ for almost all $n$, and the spectrum of $r$ evaluated at a general tuple in $\mathscr{O}_n$ avoids any prescribed finite subset of $\C$
\cite[Lemma~2.5 and Theorem~2.8]{BV}. 
In particular, $\sd_n(r)\ge1$ for almost all $n$, and then by taking direct sums of generic tuples with independent entries, $\sd_n(r)\ge 2$ for almost all $n$.

\subsection{Difference--differentials}\label{sec:diffdiff}

For a map $f$, its differential at $X$ is denoted by $\d_X f$, and
its value on a tangent vector $H$ by $\d_X f[H]$. In particular,
$$
 \d_X r_n:(\C^{n\times n})^m\longrightarrow\C^{n\times n},\qquad
 \d_X r_n[H]=\left.\frac{\d}{\d t}r_n(X+tH)\right|_{t=0}.
$$
We use $\d f$ for the differential as a one-form when $f$ is scalar-valued.

To compare evaluations of $r$ in different matrix sizes, we shall vary the upper right
block of a block triangular tuple, which results in the 
difference--differential of $r$ \cite[Chapter~2]{KVVbook}. 
Namely, for tuples
$X\in\dom_p r$ and $Y\in\dom_q r$ in the domain of a common expression,
and any $H\in(\C^{p\times q})^m$, we have
\begin{equation}\label{eq:tri}
 r\begin{pmatrix}X&H\\0&Y\end{pmatrix}=
 \begin{pmatrix}r(X)&\Delta_{X,Y} r [H]\\0&r(Y)\end{pmatrix}.
\end{equation}
The upper right block $\Delta_{X,Y}r[H]$ is the (right) \emph{difference-differential} of $r$ at $(X,Y)$ in direction $H$, and is linear in $H$. 
At $Y=X$ it equals $\d_X r_p[H]$
\cite[Theorem~4.8 and Section 4.1]{KVV}. The  difference-differential also satisfies the first order difference formula \cite[Theorem~2.11]{KVVbook}
\begin{equation}\label{eq:inner}
 \Delta_{X,Y}r[XA-AY]=r(X)A-Ar(Y) \qquad \text{for all }A\in \C^{p\times q}.
\end{equation}

For each generator $x_i$, the directional difference--differential
$\Delta_i:\free\to\free\otimes\free$ is the unique derivation determined by
$\Delta_i x_j=\delta_{ij}(1\otimes 1)$ \cite[Section~4]{KVV}.
Here, we equip $\free\otimes\free$ with the $\free$-bimodule structure $a'(a\otimes b)b'=a'a\otimes bb'$. 
At a pair of matrix points $(X,Y)$, we view elements of $\free\otimes\free$ as linear maps: a tensor $a\otimes b$ acts on a matrix direction by left
multiplication by $a(X)$ and right multiplication by $b(Y)$.
If $\Delta_i r=\sum_j a_{ij}\otimes b_{ij}$, then
\begin{equation}\label{eq:bimodule}
 \Delta_{X,Y} r [H]=\sum_{i,j}a_{ij}(X)H_i b_{ij}(Y)
\end{equation}
wherever the factors on the right are defined. The sum, product and inverse rules give
the same formula \eqref{eq:bimodule} over division algebras $D$ instead of complex matrices; 
there, the differential $\d_X r[H]\in D$ is the coefficient of the central parameter $\varepsilon$ in
$r(X+\varepsilon H)\in D[\varepsilon]/(\varepsilon^2)$.

\subsection{Conormal spaces}

For $X\in\dom_n r$, the corank of $\d_X r_n$ bounds the codimension of
$\overline{r_n(\dom_n r)}$ in $\C^{n\times n}$ from above, with equality
for general $X$.

At $X\in \dom_n r$, the source tangent space of $r_n$ is
$T_X(\dom_n r)=(\C^{n\times n})^m$ and its target tangent space is
$T_{r_n(X)}\C^{n\times n}=\C^{n\times n}$. The dual linear map is then
$$
(\d_X r_n)^*:T_{r_n(X)}^*\C^{n\times n}\longrightarrow T_X^*(\dom_n r),
\qquad \ell\longmapsto\ell\circ\d_X r_n .
$$
Via the nondegenerate bilinear form $(A,B)\mapsto\tr(AB)$, we identify the kernel of $(\d_X r_n)^*$ with the matrix space
$$
N_X=\{S\in\C^{n\times n}:
\tr(S\,\d_X r_n[H])=0
\text{ for all }H\in (\C^{n\times n})^m\},
$$
which we call the \emph{conormal space} for $r$ at $X$. 
A crucial observation for this paper is the following.

\begin{lemma}\label{lem:commut}
Every matrix in $N_X$ commutes with $r(X)$.
\end{lemma}

\begin{proof}
Let $S\in N_X$. By \eqref{eq:inner}, we have $\d_X r_n[XA-AX]=r(X)A-Ar(X)$ for all $A\in\C^{n\times n}$.
Then,
$$
\tr\big((Sr(X)-r(X)S)A\big)
=\tr\big(S(r(X)A-Ar(X))\big) 
=\tr\big(S\cdot \d_X r_n[XA-AX]\big)=0
$$
for all $A\in\C^{n\times n}$, and so $Sr(X)=r(X)S$. 
\end{proof}

Lemma \ref{lem:commut} allows us to restrict to diagonal matrices in an eigenbasis for $r(X)$ when bounding the dimension of $N_X$ for a general $X$.

\subsection{Conormal elements}

To compare the spaces $N_X$ across matrix sizes, we look for elements of the free skew field whose evaluations lie in these spaces. 
We say that $s\in\free$ is a \emph{conormal element} for $r$ if $s(X)\in N_X$ at a general tuple $X$ of size $n$, for almost all $n$. 

For $s\in\free$ consider the $\C$-linear map $\flip_s:\free\otimes\free\to\free$ by $\flip_s(a\otimes b)=bsa$. 
The conormal condition is then equivalent to
\begin{equation}\label{eq:intrinsic}
\flip_s(\Delta_i r)=0\qquad \text{for all }i=1,\dots,m
\end{equation}
by \eqref{eq:bimodule} and $\tr(s(X)a(X)H_ib(X))=\tr(b(X)s(X)a(X)H_i)$. 
By Lemma~\ref{lem:commut}, every conormal element for $r$ commutes with $r$.

\begin{example}
Let us determine the spaces of conormal elements in a few instances.

If $r=x_1^2$, then $\Delta_1 r=1\otimes x_1+x_1\otimes 1$, so a conormal element $s$ to $r$ satisfies $x_1s+sx_1=0$. Hence, $s$ commutes and anticommutes with $x_1$, so $s=0$.

If $r=x_1x_2-x_2x_1$, then $\Delta_1r=1\otimes x_2-x_2\otimes 1$ and $\Delta_2r=x_1\otimes 1-1\otimes x_1$, so \eqref{eq:intrinsic} becomes
$$
x_2s-sx_2=0 \quad \text{and}\quad sx_1-x_1s=0.
$$
Thus, $s \in\Cent(x_1)\cap\Cent(x_2)=\C(x_1)\cap \C(x_2)=\C$, and the conormal elements for $r$ are precisely the scalars.

If $r=x_1x_2x_1^{-1}x_2^{-1}$, then 
$$\Delta_1r=1\otimes x_2x_1^{-1}x_2^{-1}-x_1x_2x_1^{-1}\otimes x_1^{-1}x_2^{-1}
\quad\text{and}\quad
\Delta_2r=x_1\otimes x_1^{-1}x_2^{-1}-x_1x_2x_1^{-1}x_2^{-1}\otimes x_2^{-1},$$
so \eqref{eq:intrinsic} becomes
$$
x_2x_1^{-1}x_2^{-1}s-x_1^{-1}x_2^{-1}sx_1x_2x_1^{-1}=0 
\quad \text{and}\quad 
x_1^{-1}x_2^{-1}sx_1-x_2^{-1}sx_1x_2x_1^{-1}x_2^{-1}=0.
$$
Thus, $x_1^{-1}x_2^{-1}sx_1x_2 \in\Cent(x_2)\cap\Cent(x_1)=\C(x_2)\cap\C(x_1)=\C$, so the conormal elements for $r$ are precisely $\C r^{-1}$.
\end{example}

Proposition \ref{prop:intrinsic} below shows that spaces of conormal elements always have dimension at most one.

\section{Monodromy and matching eigenvalues}\label{sec:glue}

Our first goal is to bound $n-\sd_n(r)$ along an infinite sequence of sizes. 
To do this, we match eigenvalues across diagonal blocks for two purposes. 
First, we construct a transposition of the generic eigenvalues to determine their monodromy group. 
Second, we use the resulting symmetry to count the independent constraints that matching eigenvalues impose on conormal weights.

\subsection{Eigenvalue differentials and conormal weights}

At $r(X)$ with simple spectrum, a conormal matrix acts by a scalar on each eigenline. We identify these scalars with the coefficients of a linear relation among the eigenvalue differentials.

Let $X\in \mathscr{O}_n$ and label the eigenvalues of $r(X)$ by
$\alpha_1,\ldots,\alpha_n$. Write the characteristic polynomial of $r(Y)$ as $\chi_Y(t)=\det(tI-r(Y))$. Each $\alpha_j$ is a
simple root of $\chi_X$. The holomorphic implicit function theorem \cite[Theorem I.7.6]{FG}
therefore gives, on a common Euclidean neighbourhood $\mathscr{B}\subset \mathscr{O}_n$ of $X$, holomorphic functions
$$
\lambda_j:\mathscr{B}\longrightarrow\C,\qquad
\lambda_j(X)=\alpha_j,\qquad \chi_Y(\lambda_j(Y))=0 .
$$
The labels at $X$ determine the branches uniquely after shrinking $\mathscr{B}$.

Let $E_j$ be the spectral projector onto the $\alpha_j$-eigenline along the other eigenlines (i.e., $E_j$ is an idempotent, of rank one by simplicity of $\alpha_j$). In an eigenbasis for $r(X)$, the adjugate of $\alpha_j I-r(X)$ has just one nonzero entry, equal to $\chi_X'(\alpha_j)$. Consequently,
$$E_j=\frac{\operatorname{adj}(\alpha_j I-r(X))}{\chi_X'(\alpha_j)} .$$
This expression is rational in the entries of $X$ and the root $\alpha_j$. It gives a holomorphic projector on $\mathscr{B}$ upon replacing
$(X,\alpha_j)$ by $(Y,\lambda_j(Y))$.

To express $\d_X\lambda_j$ with $\d_Xr$ and $E_j$, we differentiate $\det(\lambda_j(X+tH)I-r(X+tH))=0$ at $t=0$.
For any matrix path $A(t)$, the derivative of $\det A(t)$ at zero is $\tr(\operatorname{adj}(A(0))A'(0))$ by Jacobi's formula. Since $\tr E_j=1$, division by $\chi_X'(\alpha_j)$ gives
\begin{equation}\label{eq:branch-differential}
\d_X\lambda_j[H]=\tr\bigl(E_j\,\d_X r_n[H]\bigr).
\end{equation}

Every $S\in N_X$ commutes with $r(X)$ and hence has the form $\sum_j w_jE_j$. 
We call $w_j$ the \emph{weight} of $S$ on the $\alpha_j$-eigenline. 
Formula~\eqref{eq:branch-differential} gives an isomorphism
\begin{equation}\label{eq:weights}
 \left\{w\in\C^n:\sum_{j=1}^n w_j\d_X\lambda_j=0  \ \text{in }T_X^*(\dom_n r)\right\}
\longrightarrow N_X, \qquad 
w\longmapsto\sum_{j=1}^n w_j E_j .
\end{equation}
Indeed, the covector on the left evaluated on $H$ is the trace pairing of the matrix on the right with $\d_X r_n[H]$.

\subsection{The ordered eigenvalue cover}

To relate \eqref{eq:weights} to the spectral dimension, we need to pass from local eigenvalue branches to the roots of the generic characteristic
polynomial. We keep track of the labelling on the cover
$$
 \widetilde{\mathscr{O}}_n=\bigl\{(Y,\alpha_1,\ldots,\alpha_n)\in \mathscr{O}_n\times\C^n:
                \chi_Y(t)=\textstyle\prod_{j=1}^n(t-\alpha_j)\bigr\}.
$$
The projection $p:\widetilde{\mathscr{O}}_n\to \mathscr{O}_n$ of this ordered cover forgets the ordering. 
Write
$t_j:\widetilde{\mathscr{O}}_n\to\C$ for the $j$\textsuperscript{th} root coordinate. 
Over $\mathscr{B}$, the inverse image is the disjoint union of the graphs of all $n!$ orderings of the branches. 
On the graph through $\widetilde X=(X,\alpha_1,\ldots,\alpha_n)$, the lift of $H\in T_X(\dom_n r)$ is
$$ \widetilde H=(H,\d_X\lambda_1[H],\ldots,\d_X\lambda_n[H]).$$
In particular, $\d_{\widetilde X}p[\widetilde H]=H$ and $\d_{\widetilde X}t_j[\widetilde H]=\d_X\lambda_j[H]$.
Note that \eqref{eq:branch-differential} computes the differential of the root coordinate $t_j$ using only $H$.

The projection $p$ is finite, 
the ordered cover $\widetilde{\mathscr{O}}_n$ is smooth, and hence its irreducible components are disjoint. The function field of each component is obtained from the rational function field in the matrix entries
by adjoining the roots, so it is the splitting field for $\chi_Y$. 
In particular, \eqref{eq:branch-differential} and \eqref{eq:weights} can also be used at the generic tuple $\Xi^{(n)}$ over this field.

By the Jacobian criterion on each component, a selection of roots is algebraically independent over $\C$ if and only if the corresponding root differentials are linearly independent at a general point of that component. Thus, the generic rank of the branch differentials is $\sd_n(r)$. 
Write $c_n$ for the dimension of $N_X$ at a general $X\in\dom_n r$ whenever $\dom_n r$ is nonempty. For every $n$ with
$\mathscr O_n\ne\emptyset$, \eqref{eq:weights} therefore gives
$$c_n=n-\sd_n(r).$$

\subsection{Matching eigenvalues across blocks}

Suppose the evaluations of $r$ at several tuples share an eigenvalue $\alpha$. We shall investigate the conormal space at a block upper triangular tuple with these tuples on the diagonal. Recall that a matrix is \emph{cyclic} if it has a single Jordan block for each eigenvalue. Every matrix commuting with a cyclic matrix is a polynomial in it. 

\begin{lemma}\label{lem:blocks}
Let $X^{(1)},\ldots,X^{(\ell)}$ be tuples of sizes $n_1,\ldots,n_\ell$ in the domain of a common expression for $r$. Suppose each $r(X^{(i)})$ has simple spectrum and
$$
 \Delta_{X^{(i)},X^{(j)}}r:(\C^{n_i\times n_j})^m
                \longrightarrow\C^{n_i\times n_j}
$$
is surjective for $i\ne j$. Let $V$ consist of the matrices $A_1\oplus\cdots\oplus A_\ell\in\bigoplus_i N_{X^{(i)}}$ such that $A_i$ and $A_j$ have equal weights on the respective $\alpha$-eigenlines whenever $r(X^{(i)})$ and $r(X^{(j)})$ share an eigenvalue $\alpha$.

For a general block upper triangular tuple $Z$ with diagonal blocks $X^{(1)},\ldots,X^{(\ell)}$, the matrix $r(Z)$ is cyclic, and taking diagonal blocks gives an injective map
$$
N_Z\longrightarrow V,\qquad S\longmapsto S_{11}\oplus\cdots\oplus S_{\ell\ell}.
$$
In particular, $c_n\le\dim V$ for $n=\sum_i n_i$.
\end{lemma}

\begin{proof}
Set $D=\bigoplus_i X^{(i)}$, and let $U$ be the space of strictly block upper triangular matrices for this decomposition. Varying one block at a time in \eqref{eq:tri} gives
$$\bigl(\d_D r_n[H]\bigr)_{ij}=\Delta_{X^{(i)},X^{(j)}}r[H_{ij}] $$
for arbitrary $H$ (see also \cite[Proposition~2.17]{KVVbook}).
The map
$$
U^m\longrightarrow r(D)+U,\qquad H\longmapsto r(D+H)
$$
thus has surjective differential at zero by the assumption, and is therefore dominant.

Cyclicity is an open condition, since it amounts to linear independence of the first $n$ powers of an $n\times n$ matrix. 
Moreover, $r(D)+U$ contains a cyclic matrix.
Indeed, in eigenbases for the diagonal blocks, put a one in position $(a,b)$ whenever $a<b$ are successive positions at which the same eigenvalue occurs on the diagonal. These entries lie in strictly upper blocks by simplicity of the individual spectra, and reordering the basis gives one Jordan block per eigenvalue.
Hence, $r(Z)$ is cyclic for general $Z=D+H$ with $H\in U^m$.

By the block formula for $\d_D r_n$ and surjectivity in both orders, 
$N_D=\bigoplus_i N_{X^{(i)}}$. In particular, $N_D\cap U=0$.
The restriction of $(\d_Z r_n)^*$ to $U$ is therefore injective at $Z=D$, so it remains injective for general $Z$ as above.
Hence, $N_Z\cap U=0$.

By Lemma~\ref{lem:commut}, every $S\in N_Z$ commutes with $r(Z)$, so $S=f(r(Z))$ for some polynomial $f$. 
In particular, $S$ is block upper triangular with diagonal blocks $S_{ii}=f(r(X^{(i)}))$.
Varying only $X^{(i)}$ in $Z$ gives a block upper triangular differential 
whose only possibly nonzero diagonal block is $\d_{X^{(i)}}r_{n_i}[H_{ii}]$. 
Pairing with $S$ shows that $S_{ii}\in N_{X^{(i)}}$. 
The weight at every occurrence of $\alpha$ is $f(\alpha)$, so the diagonal blocks give an element of $V$.
The kernel of taking the diagonal blocks is $N_Z\cap U=0$, proving injectivity. Finally, $c_n\le\dim N_Z\le\dim V$.
\end{proof}

Next, we construct families of tuples to which Lemma~\ref{lem:blocks} applies. The number of eigenvalues we can keep fixed depends on the independence of the eigenvalue differentials.

\begin{lemma}\label{lem:fixed-roots}
Let $0\le j<k$. Suppose that at a point $\widetilde X$ of the ordered cover $\widetilde{\mathscr O}_k$, the differentials
$$\d t_1,\ldots,\d t_j,\d t_b$$
are linearly independent for every $b>j$. 
There is an irreducible curve through $\widetilde X$ on this cover on which the first $j$ root coordinates are constant and each remaining one is nonconstant.
For a general pair of points on the curve with underlying tuples $X,Y$, the matrices $r(X),r(Y)$ share precisely the first $j$ eigenvalues, and  $\Delta_{X,Y}r$ is surjective.
\end{lemma}

\begin{proof}
Let $\mathcal Z\subseteq\widetilde{\mathscr O}_k$ be defined by $t_i=t_i(\widetilde X)$ for $1\le i\le j$.
By the linear independence assumption, $\mathcal Z$ is smooth at $\widetilde X$ and each remaining root coordinate has nonzero differential on $T_{\widetilde X}\mathcal Z$.
If $\mathcal Z$ has dimension $d$ at $\widetilde X$, cut it by $d-1$ general hyperplanes through $\widetilde X$. The intersection is smooth of dimension one there, and none of these differentials vanishes on
its tangent line; let $\mathcal C$ be the irreducible component through $\widetilde X$. Since each remaining root varies on this curve $\mathcal C$, two general points share precisely the first $j$ roots.

Fix an expression for $r$ defined at the tuple underlying $\widetilde X$. 
Near $\widetilde X$ on the curve $\mathcal C$, the spectral projectors applied to suitable fixed vectors give a regularly varying eigenbasis. In the respective eigenbases at general $X$ and $Y$ on $\mathcal C$, consider the map
$$ H\longmapsto \bigl((\Delta_{X,Y}r[H])_{ii}\bigr)_{i=1}^j .$$
At the pair $(\widetilde X,\widetilde X)$, its coordinates are the first $j$ eigenvalue differentials applied to $H$ by
\eqref{eq:branch-differential}, so the map is surjective. 
By openness, it remains surjective for a general pair on the curve. 
All other entries can be varied independently without changing these $j$ entries: 
indeed, writing $\lambda_a(X)$ and $\lambda_b(Y)$ for the labelled roots, \eqref{eq:inner} gives
$$
\bigl(\Delta_{X,Y}r[XA-AY]\bigr)_{ab} =(\lambda_a(X)-\lambda_b(Y))A_{ab}
$$
in these bases; the coefficient vanishes precisely when $a=b\le j$. 
\end{proof}

\subsection{Monodromy of the generic spectrum}

By the definition of the spectral dimension, we know that some $\sd_n(r)$ eigenvalues can vary independently. 
This subsection shows that \emph{any} choice of that many eigenvalues can vary independently.

\begin{proposition}\label{prop:monodromy}
For almost all $n$, the Galois group of the characteristic polynomial of $r(\Xi^{(n)})$ over the field of the matrix entries is full symmetric group $\mathfrak{S}_n$.
Consequently, the differentials of any $\sd_n(r)$ distinct eigenvalue
branches are independent at a general tuple, and restriction of the generic conormal space to any $c_n$ eigenlines
is an isomorphism onto their weight coordinates.
\end{proposition}

Let $G_n$ denote the Galois group in Proposition~\ref{prop:monodromy}.
We first use direct sums to show that $G_n$ acts primitively on the roots; it then suffices to construct a single transposition in $G_n$. 

Analytic continuation of the roots along loops in $\mathscr{O}_n$ based at $X$ realises $G_n$ as a permutation group on the eigenvalues of $r(X)$, up to a choice of labelling \cite[Section I]{Harris}. 
Indeed, given $X\in\mathscr{O}_n$, let $\mathcal Z$ be the irreducible component of $\widetilde{\mathscr{O}}_n$ containing a chosen labelling $\widetilde X$ of the eigenvalues at $X$. If continuation along a loop based at $X$ induces a permutation $\sigma$, then $\sigma(\widetilde X)\in \mathcal Z$. Since the components of the ordered cover are disjoint, $\sigma (\mathcal Z)=\mathcal Z$. Thus, $\sigma$ induces an automorphism of the splitting field $\C(\mathcal Z)$ fixing the matrix entries and permuting the generic roots accordingly. 
Conversely, every element of $G_n$ induces a permutation of the root coordinates preserving $\mathcal Z$. Since $\mathcal Z$ is path-connected, this permutation is realised by continuation along a loop based at $X$.

\begin{lemma}\label{lem:transitive}
For almost all $n$, the characteristic polynomial of $r(\Xi^{(n)})$ is irreducible over the rational function field in the entries of $\Xi^{(n)}$. Moreover, $G_n$ acts primitively on the roots. 
\end{lemma}

\begin{proof}
Over the centre of $\UD_{m,n}$, the minimal polynomial of $r(\Xi^{(n)})$ is irreducible.
For almost all $n$ it has degree $n$ because $r(\Xi^{(n)})$ has simple spectrum. 
It therefore equals the characteristic polynomial $\chi_{\Xi^{(n)}}$.

Over the field of the matrix entries, simultaneous conjugation permutes the monic irreducible factors of $\chi_{\Xi^{(n)}}$. Each factor has a finite orbit, and its stabiliser is closed (equality with the original factor is a polynomial condition after clearing denominators).
Since a connected algebraic group has no proper closed subgroup of finite index, it follows that $\mathrm{GL}_n$ fixes each factor. 
Its coefficients are consequently invariant rational functions, which belong to the centre of $\UD_{m,n}$ by \cite[Theorem~14.16]{Sal}. 
Irreducibility over the centre now gives irreducibility over the field of the matrix entries. In particular, $G_n$ is transitive.

Now choose $k$ so that in every size at least $k$, 
the generic characteristic polynomial as above is irreducible. 
Let $n>2(k+1)$ and $a\in\{k,k+1\}$. 
Then $G_n$ contains a subgroup fixing $a$ roots pointwise and acting transitively on the others. 
Indeed, fix a tuple $X\in\mathscr O_a$, and let $Y$ vary in the nonempty open subset $U$ of
$\mathscr O_{n-a}$ where the spectra of $r(X)$ and $r(Y)$ are disjoint.
By irreducibility of $\chi_{\Xi^{(n-a)}}$, the cover
$$
\{(Y,\lambda)\in U\times\C:\chi_Y(\lambda)=0\} \longrightarrow U,
\qquad (Y,\lambda)\mapsto Y
$$
is irreducible, and hence path-connected. Thus, any two points in the same fibre can be joined by a path, which projects to
a loop in $U$. 
Consequently, continuation along loops in $U$ acts transitively on the roots of $\chi_Y$, while the corresponding loops of $X\oplus Y$ fix all roots of $\chi_X$.

Finally, consider a $G_n$-invariant partition with at least two parts. 
By transitivity, all parts have the same size $b\le n/2$. 
For either choice of $a\in\{k,k+1\}$, the subgroup above preserves each part containing a fixed root. If such a part contained a moving root, it would contain all $n-a>n/2$ moving roots. 
The $a$ fixed roots thus form a union of parts. Hence $b$ divides both $k$ and $k+1$, so $b=1$.
\end{proof}

We now arrange for two simple spectra to meet in one eigenvalue; 
Lemma~\ref{lem:blocks} will turn this coincidence into a double root that splits under a perturbation, leading to a transposition in the Galois group $G_n$.

\begin{lemma}\label{lem:transposition}
For almost all $n$, there is a loop in $\mathscr O_n$ whose continuation exchanges exactly two eigenvalues.
\end{lemma}

\begin{proof}
Fix an expression for $r$ and choose $k$ large enough that it is generically defined in size $k$, Lemma~\ref{lem:transitive} applies, and $\sd_k(r)\ge2$. 
All roots of the generic characteristic polynomial $\chi_{\Xi^{(k)}}$ are transcendental over $\C$, 
so algebraic dependence over $\C$ defines a $G_k$-invariant equivalence relation on them. 
Since $\sd_k(r)\ge2$, there is more than one class; by primitivity of $G_k$, the classes are therefore singletons, so any two distinct roots are algebraically independent.

Thus, Lemma~\ref{lem:fixed-roots} applies with $j=1$ at a general point
of the ordered cover. Take a general pair on the resulting curve, with underlying tuples $X,Y$ in the domain of the chosen expression for $r$.
Let $\alpha$ be the unique common eigenvalue of $r(X)$ and $r(Y)$.
By Lemma~\ref{lem:blocks}, there is a block upper triangular tuple $Z$ with diagonal blocks $X,Y$ such that $r(Z)$ is cyclic, and taking diagonal blocks is injective on $N_Z$.

Since the $\alpha$-eigenspace of $r(Z)$ is one-dimensional,
$A=\operatorname{adj}(\alpha I-r(Z))$ is nonzero. Each diagonal block
of $A$ is the adjugate of the corresponding block of $\alpha I-r(Z)$
times the determinant of the other diagonal block; both determinants vanish, so both diagonal blocks of $A$ are zero. 
By injectivity, $A\notin N_Z$. 
Choose $H$ with $\tr(A\,\d_Z r_{2k}[H])\ne0$ and put $p_\varepsilon(t)=\det(tI-r(Z+\varepsilon H))$. 
Jacobi's formula gives
\begin{equation}\label{e:derchar}
   \left.\frac{\d}{\d\varepsilon}p_\varepsilon(\alpha)
   \right|_{\varepsilon=0}=-\tr(A\,\d_Z r_{2k}[H])\ne0.
\end{equation}

All roots of $p_0$ are simple except for the double root $\alpha$.
By \eqref{e:derchar} and $p_0''(\alpha)\ne0$, the inverse function theorem applied to 
$(t,\varepsilon)\mapsto(p_\varepsilon(t),p_\varepsilon'(t))$ 
shows that $(\alpha,0)$ is an isolated common zero. 
The polynomial $p_\varepsilon$ therefore has only simple roots for all sufficiently small $\varepsilon\ne0$.

All roots except the two coalescing at $\alpha$ extend holomorphically across zero. 
If continuation along a small $\varepsilon$-circle about zero fixed these two roots as well, either of them would define a bounded
holomorphic function $\lambda(\varepsilon)$ on the punctured disc, extending holomorphically across zero with $\lambda(0)=\alpha$. Differentiating $p_\varepsilon(\lambda(\varepsilon))=0$ at zero would then give
$$
0=p_0'(\alpha)\lambda'(0)+
    \left.\frac{\d}{\d\varepsilon}p_\varepsilon(\alpha)\right|_{\varepsilon=0}
   =\left.\frac{\d}{\d\varepsilon}p_\varepsilon(\alpha)\right|_{\varepsilon=0},
$$
contrary to \eqref{e:derchar}. Thus the circle exchanges precisely two roots, which establishes the lemma in size $n=2k$.

For each sufficiently large $n$, choose a tuple $Z^{(0)}$ of size $n-2k$ such that $r(Z^{(0)})$ has simple spectrum
disjoint from that of $r(Z)$. 
Shrinking the circle if necessary, the loop
$(Z+\varepsilon H)\oplus Z^{(0)}$ exchanges the same two eigenvalues and fixes all the others.
\end{proof}

\begin{proof}[Proof of Proposition~\ref{prop:monodromy}]
Form a graph on the roots of the generic characteristic polynomial by joining two roots whenever their transposition belongs to $G_n$.
Conjugation by $G_n$ preserves the set of these transpositions, so the connected components form a $G_n$-invariant partition. 
For almost all $n$, the graph has an edge by Lemma~\ref{lem:transposition} and is therefore connected by Lemma~\ref{lem:transitive}. Its edge transpositions thus generate $\mathfrak{S}_n$, so $G_n=\mathfrak{S}_n$.

Finally, some $\sd_n(r)$ root coordinates have independent differentials by the Jacobian criterion. 
The action of $\mathfrak{S}_n$ gives the same for every choice of that many roots. 
By \eqref{eq:weights}, a conormal matrix with zero weights in $c_n$ specified positions is therefore zero. The restriction is an isomorphism by equality of dimensions.
\end{proof}

\subsection{Bounding the generic conormal dimension}

We now double the matrix size by matching eigenvalues of two blocks.
Once the common weights determine both conormal matrices, the generic conormal dimension cannot increase under further doubling.

\begin{proposition}\label{prop:bounded}
We have $c\coloneq\liminf_{n\to\infty}c_n<\infty$.
\end{proposition}

\begin{proof}
Choose $k_0$ such that Proposition~\ref{prop:monodromy} holds and $\sd_k(r)\ge2$ for every $k\ge k_0$.
For $k\ge k_0$, put $j=\min\{c_k,\sd_k(r)-1\}$.
Since $j+1\le\sd_k(r)$, Proposition~\ref{prop:monodromy} allows us to apply Lemma~\ref{lem:fixed-roots} at a general point of the ordered cover.
Take a general pair of points on the resulting curve, with underlying tuples $X,Y$. As the curve passes through a general point, both $N_X$ and $N_Y$ have dimension $c_k$, and restriction to the first $j$ weights maps each space onto $\C^j$ by Proposition~\ref{prop:monodromy}.

The space $V$ in Lemma~\ref{lem:blocks} is the kernel of the surjective map from $N_X\oplus N_Y$ to $\C^j$ taking the differences of these weights. Hence,
\begin{equation}\label{eq:doubling}
c_{2k}\le\dim V=2c_k-\min\{c_k,\sd_k(r)-1\}.
\end{equation}
Starting with $k=k_0$, let us double $k$ repeatedly.
As long as $\sd_k(r)\le c_k$, \eqref{eq:doubling} gives
$$\sd_{2k}(r)-1\ge3(\sd_k(r)-1).$$
The positive integer $\sd_k(r)-1$ cannot keep growing by a factor of at least three, since its upper bound $k$ only doubles. Thus, $\sd_k(r)>c_k$ eventually. 
Now \eqref{eq:doubling} gives $c_{2k}\le c_k$, so $\sd_{2k}(r)>c_{2k}$ as well. All subsequent doublings therefore give a bounded sequence of conormal dimensions $c_k$.
\end{proof}

\section{From conormal matrices to conormal elements}\label{sec:lift}

By Proposition~\ref{prop:bounded}, $c=\liminf_{n\to\infty}c_n$ is finite. By comparing conormal weights in different sizes, we shall show that $c_n=c$ for almost all $n$, and construct $c$ linearly independent conormal elements in $\Cent(r)$.

\subsection{Eigenlines and joint points}\label{sec:curve}

In Section~\ref{sec:glue}, we matched eigenvalues at two points of a curve of tuples of the same size. 
To apply Lemma~\ref{lem:blocks} in different sizes, we need to know when a common eigenvalue allows us to
match conormal weights. 
The eigenvalue alone need not suffice (see Example~\ref{ex:squared} below). 
We must also keep track of how the centraliser acts on the two eigenlines.

Let $\mathscr C_r$ be the smooth projective curve with function field $K=\Cent(r)$. 
Since $r$ itself belongs to $K$, we can view it as a nonconstant rational function on $\mathscr C_r$, so it defines a finite morphism $r:\mathscr C_r\to\mathbb P^1$. 
Hence $r(X)$ denotes a matrix when $X$ is a matrix tuple, whereas $r(p)$ denotes the value of this rational function at a point $p\in \mathscr C_r$.

To relate the two evaluations, fix $s\in K$ with $K=\C(r,s)$.
For almost all $n$, at a general tuple $X$ of size $n$, the matrix $r(X)$ has simple spectrum and $s(X)$ is defined. 
Let $\lambda$ be an eigenvalue of $r(X)$. Since $s(X)$ commutes with $r(X)$, it acts on the $\lambda$-eigenline by a scalar $\mu$. The pair $(\lambda,\mu)$ satisfies the polynomial relation between $r$ and $s$. 
As $K=\C(r,s)$, the rational map $(r,s):\mathscr C_r\dashto\A^2$ is birational onto its image.
The pair $(\lambda,\mu)$, away from finitely many exceptional points, determines a unique $p\in\mathscr C_r$ with $r(p)=\lambda$ and $s(p)=\mu$. We call $p$ the \emph{joint point} of the $\lambda$-eigenline of $r(X)$. 
For any $f\in K$, writing $f$ as a rational function of $r$ and $s$ shows that $f(X)$ acts on the same eigenline by the scalar $f(p)$ (as long as $f$ does not have a pole at $X$ or $p$).

At the generic tuple $X=\Xi^{(n)}$, $\lambda$ is transcendental over $\C$, so the pair avoids the exceptional points. Moreover, $p$ is defined over the splitting field of the characteristic polynomial of $r(X)$. Indeed, the spectral projector $E$ for $\lambda$ is defined over that field, and $\mu=\tr(E s(X))$. 

\begin{example}\label{ex:squared}
To see why joint points matter for matching conormal weights, consider $r=x_1^2$. Its centraliser is $\C(x_1)$, so $\mathscr C_r=\mathbb P^1$ and $r(p)=p^2$ in the affine coordinate $p$. Suppose $X_1^2$ and $Y_1^2$ have simple spectra and share a nonzero eigenvalue $\alpha$, with respective spectral projectors $E$ and $F$. Write $X_1E=\lambda E$ and $Y_1F=\mu F$, so that $\lambda^2=\mu^2=\alpha$. The corresponding joint points are $\lambda$ and $\mu$. 
Since $\Delta_{X,Y}r[H]=X_1H_1+H_1Y_1$, we have
\[
E\,\Delta_{X,Y}r[H]F=(\lambda+\mu)EH_1F.
\]
Thus, the corresponding entry can vary freely precisely when the two joint points coincide.
\end{example}

Lemma~\ref{lem:mixed} below shows that this criterion holds for arbitrary nonconstant noncommutative rational functions in sufficiently large sizes. To prove it, we first show how to detect linear independence over $K$ on a single eigenline.

\begin{lemma}\label{lem:wronskian}
Suppose $a_1,\ldots,a_\ell\in\free$ are right linearly independent over $K$.
Let $X=\Xi^{(n)}$, and work over the algebraic closure of the field generated by the entries of $X$. 
The following holds for almost all $n$. 

For every nonzero right eigenvector $v$ of $r(X)$, 
the columns $a_1(X)v,\ldots,a_\ell(X)v$ are linearly independent. 
Left independence gives the analogous assertion for rows and left eigenvectors.
\end{lemma}

\begin{proof}
Let $\delta:\free\to\free$ be the inner derivation $a\mapsto ra-ar$. Since $\ker\delta=K$, the Wronskian criterion for division rings \cite[Theorem~4.9]{LL} shows that
$$W=\left(\delta^{i-1}(a_j)\right)_{i,j=1,\dots,\ell}$$ 
is invertible over $\free$. 
Let $n$ be sufficiently large so that both $W$ and its inverse admit evaluations at $X$. 
If $r(X)v=\lambda v$, then
$(\delta^i a_j)(X)v=(r(X)-\lambda I)^i a_j(X)v$.
Thus, $\sum_j \eta_j a_j(X)v=0$ implies
$$W(X)\begin{pmatrix}
\eta_1 v \\ \vdots \\ \eta_\ell v
\end{pmatrix}=0,$$
and so $\eta_1=\cdots=\eta_\ell=0$. 
\end{proof}

In eigenbases for $r(X)$ and $r(Y)$, formula~\eqref{eq:inner} accounts for all entries of $\Delta_{X,Y}r[H]$ indexed by unequal eigenvalues.
For a common eigenvalue, the next lemma determines whether the corresponding entry can vary with $H$.

\begin{lemma}\label{lem:mixed}
For almost all $n$, there is a dense open set in $\dom_n r$ with the following property. 

Let $X,Y$ belong to these sets, possibly in different sizes, let $\alpha$ be a common eigenvalue of $r(X)$ and $r(Y)$, and let $E,F$ be their respective spectral projectors for $\alpha$. 
If the two eigenlines give distinct joint points on $\mathscr C_r$, both maps
$$
 H\longmapsto E\,\Delta_{X,Y} r [H]F,\qquad
 H'\longmapsto F\,\Delta_{Y,X} r [H']E
$$
vanish identically. If they have the same joint point, both maps are nonzero.
\end{lemma}

\begin{proof}
Choose a left $K$-basis $a_\nu$ of the span of the left factors in \eqref{eq:bimodule},
and write $a_{ij}=\sum_\nu f_{ij\nu}a_\nu$
with $f_{ij\nu}\in K$. In each sufficiently large size, take a dense open set where the chosen expressions are defined, the spectrum of $r$ is simple, and every eigenline has a well-defined joint point at which the $f_{ij\nu}$ are regular. 
By Lemma~\ref{lem:wronskian}, we can further require that for every left eigenvector $u$ of $r(X)$, the rows $u a_\nu(X)$ are linearly independent. By Proposition~\ref{prop:monodromy}, we can further require that every eigenvalue branch have nonzero differential.

Write $p,q$ for the joint points of the two chosen eigenlines. 
Apply \eqref{eq:tri} to $rs=sr$ and multiply its upper right block on the left by $E$ and on the right by $F$. 
The terms containing $\Delta_{X,Y} s [H]$ cancel because $E r(X)=\alpha E$ and $r(Y)F=\alpha F$. 
What remains is
$$(s(p)-s(q))\, E\,\Delta_{X,Y} r [H]F=0.$$
If $p\ne q$, then $s(p)\ne s(q)$ since $r(p)=r(q)$ and the pair of coordinates determines the joint point. Thus the first map vanishes.

Now suppose $p=q$. Choose a left $\alpha$-eigenvector $u_X$ of $r(X)$ and a right $\alpha$-eigenvector $v_Y$ of $r(Y)$. 
Since $u_Xf_{ij\nu}(X)=f_{ij\nu}(p)u_X$ and $p=q$,
\begin{equation}\label{e:pairing}
u_X\,\Delta_{X,Y} r [H]v_Y=
\sum_{i,\nu}u_X a_\nu(X)H_i
\left(\sum_j f_{ij\nu}(q)b_{ij}(Y)v_Y\right).
\end{equation}
Choose a left $\alpha$-eigenvector $u_Y$ of $r(Y)$ with $u_Yv_Y=1$.
By \eqref{eq:branch-differential} and the choice of the open sets, there is a direction $H'$ with $u_Y\,\d_Y r[H']v_Y\ne0$.
Since the rows $u_Xa_\nu(X)$ are independent, we can choose each $H_i$ so that
$$u_Xa_\nu(X)H_i=u_Ya_\nu(Y)H'_i\qquad\text{for every }\nu.$$
Thus, \eqref{e:pairing} gives $u_X\,\Delta_{X,Y}r[H]v_Y=u_Y\,\d_Y r[H']v_Y\ne0$.

Interchanging $X$ and $Y$ proves the assertion for the second map in both cases.
\end{proof}

\subsection{Conormal weights as functions on the curve}

An element of $K$ acts on each eigenline by its value at the joint point.
To construct conormal elements, we therefore seek conormal matrices whose weights are given in every sufficiently large size by the same rational functions on $\mathscr C_r$.

\begin{proposition}\label{prop:descend}
For almost all $n$, we have $c_n=c$. 
Moreover, there exist $c$ conormal elements for $r$ in $K$ that are linearly independent over $\C$.
\end{proposition}

By Proposition~\ref{prop:bounded}, we can choose $k>2c$ with $c_k=c$, large enough for Proposition~\ref{prop:monodromy} and Lemma~\ref{lem:mixed} to apply in size $k$. 
As $c+1\le k-c=\sd_k(r)$, Proposition~\ref{prop:monodromy} allows us to apply Lemma~\ref{lem:fixed-roots} with $j=c$ at a general point of $\widetilde{\mathscr O}_k$. 
Let $\mathscr T$ be the smooth projective model of the resulting curve, and write
$$Y:\mathscr T\longdashto\dom_k r$$
for the map to the underlying tuples. The root coordinates give a labelling of the eigenvalues of $r(Y(\tau))$ by rational functions of $\tau$. 
The first $c$ are constant and all others are nonconstant.
Since we started at a general point, for general $\tau$ the tuple $Y(\tau)$ lies in the open set of Lemma~\ref{lem:mixed}, and restriction to any $c$ weights gives an isomorphism $N_{Y(\tau)}\to\C^c$.

For each $j>c$, the joint point of the $j$\textsuperscript{th} eigenline defines a rational map $\gamma_j$ from $\mathscr T$ to $\mathscr C_r$. Its composition with $r$ is the $j$\textsuperscript{th} eigenvalue,
so $\gamma_j$ is nonconstant and extends to a finite morphism $\mathscr T\to\mathscr C_r$. 
These maps allow us to match each eigenline in size $n$ with an eigenline in size $k$ having the same joint point; in the proof of Proposition~\ref{prop:descend} below, we need to vary the match for one eigenline while keeping
all the other matches fixed.

\begin{lemma}\label{lem:compare}
Let $k$ and $Y:\mathscr T\longdashto\dom_k r$ be as above.  Let $X=\Xi^{(n)}$, and let $L$ be the algebraic closure of the field generated by its entries. The following holds over $L$ for almost all $n$.

Label the eigenvalues of $r(X)$ by $\lambda_1,\ldots,\lambda_n$. 
For each $1\le i\le n$, let $q_i$ be the joint point of the $\lambda_i$-eigenline, choose any $c<j_i\le k$ and any $\tau_i\in\gamma_{j_i}^{-1}(q_i)$, and denote $Y_i=Y(\tau_i)$. 
Prescribe the same weights $v_1,\ldots,v_c\in\C$ on the first $c$ eigenlines of each $r(Y_i)$, and let $Z_i\in N_{Y_i}$ be the conormal matrix with these weights. 
Then there is a matrix in $N_X$ whose weight on the $\lambda_i$-eigenline equals the weight of $Z_i$ on the  $j_i$\textsuperscript{th} eigenline of $r(Y_i)$, for every $i$.

Moreover, $c_N=c$ for almost all $N$.
\end{lemma}

\begin{proof}
Fix $n$ sufficiently large for Proposition~\ref{prop:monodromy}
and Lemma~\ref{lem:mixed} to apply, and so that $\sd_n(r)\ge2$ and $c_N\ge c$ for every $N\ge n$. 
The latter is possible since the $c_N$ are integers with $\liminf_{N\to\infty}c_N=c$.

By Proposition~\ref{prop:monodromy}, any two distinct eigenvalues
of $r(X)$ are algebraically independent over $\C$.
In particular, each $\lambda_i$ is transcendental, so $q_i$ is
a generic point of $\mathscr C_r$ and every lift $\tau_i$ is a
generic point of $\mathscr T$. Consequently, $Y$ is defined at
each $\tau_i$, and by the choice of the curve in
Lemma~\ref{lem:fixed-roots} and Proposition~\ref{prop:monodromy},
there exists a unique $Z_i\in N_{Y_i}$ with the prescribed weights.

We shall apply Lemma~\ref{lem:blocks} over $L$ with diagonal blocks $X,Y_1,\ldots,Y_n$. Let us first verify its hypotheses.

For every $i$, all eigenvalues of $r(Y_i)$ are algebraic over $\C(\lambda_i)$ since $r\circ\gamma_{j_i}$ is finite and takes
$\tau_i$ to $\lambda_i$. Hence $r(X)$ and $r(Y_i)$ share only $\lambda_i$. The corresponding eigenlines have the same joint point $q_i$, so Lemma~\ref{lem:mixed} gives surjectivity onto
the corresponding entry in both orders. All other entries can be varied independently by \eqref{eq:inner}.

For $i\ne j$, algebraic independence of $\lambda_i,\lambda_j$ implies that $(\tau_i,\tau_j)$ is a generic point of $\mathscr T^2$.
Lemma~\ref{lem:fixed-roots} therefore gives surjectivity of $\Delta_{Y_i,Y_j}r$, and $r(Y_i)$ and $r(Y_j)$ share precisely the first $c$ eigenvalues.

Let $V\subseteq N_X\oplus\bigoplus_{i=1}^n N_{Y_i}$ be the space in Lemma~\ref{lem:blocks}. For an element of $V$, the $c$ common weights on the constant eigenvalues determine its component at each $Y_i$ by the choice of the curve $\mathscr T$. Since the weight at $\lambda_i$ is the same at $X$ and $Y_i$, these components determine all the weights at $X$. 
Thus, restriction to the $c$ common weights is injective on $V$. 
By Lemma~\ref{lem:blocks},
$$
c\le c_{(k+1)n}\le\dim V\le c.
$$
Hence, restriction to the common weights is an isomorphism $V\to L^c$. The element of $V$ with common weights $v_1,\ldots,v_c$ has component $Z_i$ at each $Y_i$, so its component at $X$ is the required matrix in $N_X$.

It remains to prove stabilisation. 
We may append arbitrarily many diagonal blocks of the form $Y(\tau)$ for general $\tau\in\mathscr T(\C)$. Indeed, their spectra under $r$ are disjoint from that of $r(X)$, and Lemma~\ref{lem:fixed-roots}
ensures the same pairwise properties as above among all the blocks of size $k$. 
Since the $c$ common weights determine the conormal matrix on each additional block as well, the same dimension argument as above gives
$$
c_{(k+1)n}=c_{(k+1)n+k}=c_{(k+1)n+2k}=\cdots=c.
$$
As $(k+1)n\equiv n\pmod{k}$, taking $k$ consecutive sufficiently
large values of $n$ gives $c_N=c$ for almost all $N$.
\end{proof}

\begin{proof}[Proof of Proposition~\ref{prop:descend}]
Lemma~\ref{lem:compare} gives $c_n=c$ for almost all $n$.
It remains to construct the desired conormal elements when $c>0$. 
We show that the weight assigned to each eigenline by Lemma~\ref{lem:compare} depends only on its joint point and is a rational function of that point.

For general $\tau\in\mathscr T$, the first $c$ weights uniquely determine a matrix in $N_{Y(\tau)}$. 
Thus, for each $j>c$, there is a unique row vector $u_j(\tau)$ such that
$$
w_j=u_j(\tau)
\begin{pmatrix}
w_1\\ \vdots \\w_c
\end{pmatrix}
$$
for every conormal matrix in $N_{Y(\tau)}$ with weights
$w_1,\ldots,w_k$.
The entries of $u_j(\tau)$ lie in $\C(\mathscr T)$ because the projectors and the equations \eqref{eq:weights} are rational on the ordered cover.

Let $X$, $j_i$ and $\tau_i$ be as in Lemma~\ref{lem:compare}.
Prescribe the same first $c$ weights $v=(v_1,\ldots,v_c)^{\mathsf T}\in\C^c$ for all the conormal matrices $Z_i\in N_{Y_i}$. 
By Lemma~\ref{lem:compare}, there exists a matrix in $N_X$ whose weight on the $\lambda_i$-eigenline is $u_{j_i}(\tau_i)v$ for every $i$.

Fix $i$ and keep the choices for all other indices fixed; we claim that this weight $u_{j_i}(\tau_i)v$ is independent of the choice of $c<j_i\le k$ and $\tau_i\in\gamma_{j_i}^{-1}(q_i)$. 
Indeed, if $\gamma_j(\tau)=\gamma_{j'}(\tau')=q_i$, the two applications of Lemma~\ref{lem:compare} give conormal weight vectors at $X$ that agree in every position except possibly $i$. 
Their difference therefore gives the relation
$$
\bigl(u_j(\tau)v-u_{j'}(\tau')v\bigr)\,\mathrm d_X\lambda_i=0.
$$
Since $\mathrm d_X\lambda_i\ne0$, the two weights agree in position $i$ as well. 
Taking $v$ among the standard unit vectors for $\C^c$ shows that the row $u_j(\tau)$ has the same value for every $j>c$ and every lift $\tau$ of the generic point $q_i$.

Fix one of the finite maps $\gamma_{j_0}\colon\mathscr T\to\mathscr C_r$ with $j_0>c$. 
Via the pullback $\gamma_{j_0}^*$, regard $\C(\mathscr C_r)$ as a subfield of $\C(\mathscr T)$. 
Take the field trace of each entry of $u_{j_0}$ to $\C(\mathscr C_r)$ and divide by $\deg\gamma_{j_0}$.
The resulting row $(s_1,\ldots,s_c)\in\C(\mathscr C_r)^c$ evaluates at $q_i$ to the average of $u_{j_0}$ over $\gamma_{j_0}^{-1}(q_i)$.
Since the values agree for all lifts and all $j>c$, we obtain
\begin{equation}\label{e:pullback}
u_j=\bigl(\gamma_j^*(s_1),\ldots,\gamma_j^*(s_c)\bigr)\qquad \text{for all }j>c.
\end{equation}
Lemma~\ref{lem:compare} applied to the standard unit vector $v=e_\ell\in \C^c$ gives a matrix $S_\ell\in N_X$ whose weight on the eigenline with joint point $q_i$ is
$$\big(s_1(q_i),\ldots,s_c(q_i)\big)e_\ell=s_\ell(q_i).$$
Since $s_\ell\in K\subset\free$, the matrix $s_\ell(X)$ acts on that eigenline by the same scalar. 
The eigenlines of $r(X)$ span the whole space, so $s_\ell(X)=S_\ell\in N_X$. 
As this holds for almost all $n$, each $s_\ell$ is a conormal element for $r$.

Since $k>2c$, the $c$ rows $u_{c+1},\dots,u_{2c}$ are independent over $\C(\mathscr T)$ because restriction to the corresponding $c$ weights is an isomorphism at a general $Y(\tau)$. Since for any $\alpha_1,\dots,\alpha_c\in\C$,
$$
\begin{pmatrix}
s_1& \cdots & s_c
\end{pmatrix}
\begin{pmatrix}
\alpha_1 \\ \vdots \\ \alpha_c
\end{pmatrix}=0\qquad\implies\qquad
u_j
\begin{pmatrix}
\alpha_1 \\ \vdots \\ \alpha_c
\end{pmatrix}=0\quad\text{for }j>c
$$
by \eqref{e:pullback}, it follows that $s_1,\ldots,s_c$ are linearly independent over $\C$.
\end{proof}

\section{Linear dependence of conormal elements}\label{sec:symbol}

Proposition~\ref{prop:descend} gives $c$ linearly independent solutions in $\free$ to the conormal equations \eqref{eq:intrinsic}, where $c=n-\sd_n(r)$ for all sufficiently large $n$. 
The following bound completes the proof of Theorem~\ref{thm:main}.

\begin{proposition}\label{prop:intrinsic}
The space of conormal elements for $r$ has dimension at most one over $\C$.
\end{proposition}

The conormal equations are linear in the unknown element $s$, but their coefficients act on both sides of $s$. To bound their solution space, we shall embed the free skew field into a division algebra of Laurent series obtained by Gerstenhaber's deformation of a commutative field \cite{Ger}. 
The leading coefficients of solutions then satisfy an ordinary differential equation arising from \eqref{eq:intrinsic}, and its solution space is sufficiently restrictive.

\subsection{A deformation embedding}

Let $E$ be a field over $\C$ with two commuting derivations $D_1,D_2$,  and let $\h$ be a central indeterminate. 
Extend $D_1,D_2$ coefficientwise to $\C(\!(\h)\!)$-linear derivations on $E(\!(\h)\!)$. Define the product
\begin{equation}\label{eq:star}
 a\star b=\sum_{j\ge0}\frac{\h^j}{j!}(D_1^ja)(D_2^jb)
\end{equation}
on $E[\![\h]\!]$. Since $D_1$ and $D_2$ commute, this product is associative.
Inverting $\h$ extends the product to $E(\!(\h)\!)$.
After factoring out a power of $\hbar$, inverses are obtained recursively, 
so the resulting ring $\Ger (E)=( E(\!(\h)\!),\star)$ is a division algebra \cite[Section 2]{Ger}.

For earlier applications of Gerstenhaber's construction (for different fields and commuting derivations) to noncommutative polynomials, see  \cite{ML,YSY}. 
Here, we apply it in the most generic way, to a differential field whose generators and their successive derivatives are algebraically independent. 
Let
$$\mathcal J=\mathbb C\bigl(u_{i,(a,b)}:1\le i\le m,\ a,b\in\N_0\bigr)$$
be the rational function field with commuting derivations given by
$$
D_1u_{i,(a,b)}=u_{i,(a+1,b)},\qquad
D_2u_{i,(a,b)}=u_{i,(a,b+1)}.
$$
Denote $u_i=u_{i,(0,0)}$; then $u_{i,(a,b)}=D_1^aD_2^b u_i$. These variables are called \emph{jet coordinates}, as those with $a+b\le k$ record the values at a point of $m$ functions of two variables and of all their partial derivatives through order $k$. 
For a pair $\alpha=(a,b)$ we write $D^\alpha=D_1^aD_2^b$ and say that $u_{i,\alpha}=D^\alpha u_i$ is a jet coordinate of order $a+b$.

\begin{lemma}\label{lem:faith}
Evaluation at $u=(u_1,\ldots,u_m)$ embeds $\free$ in $\Ger (\mathcal J)$.
If $r\in \free\setminus\C$, at least one Laurent coefficient of $r(u)$ lies outside $\C$.
\end{lemma}

\begin{proof}
The free skew field is obtained from $\alg$ by universally inverting its full square matrices \cite[Corollary~7.5.14]{Cohn}. Thus, we need to show that $P(u)$ is invertible over $\Ger (\mathcal J)$ for every full matrix $P$ over $\alg$.
By Higman's linearisation trick \cite[Section 5.8]{Cohn}, it suffices to assume that $P$ is affine linear in $x_1,\dots,x_m$. 

We shall first construct a
tuple $w$ congruent to $u$ modulo $\h$ at which $P(w)$ is invertible. 
Extend $D_1,D_2$ to $L=\mathcal J(t_1,t_2)$ by $D_i t_j=\delta_{ij}$.
Observe that the centre of $\Ger (L)$ contains $\C(\!(\h)\!)$. 
In $\Ger (L)$, we have $t_1\star t_2-t_2\star t_1=\h$ by \eqref{eq:star}.
Consequently, $\Ger (L)$ has infinite dimension over its centre, as a commutator cannot equal a nonzero scalar in a finite-dimensional algebra (by the folklore trace argument). 
Since $P$ is full and $\Ger (L)$ is infinite-dimensional over its infinite centre, 
there is $b\in \Ger (L)^m$ such that $P(b)$ is invertible over $\Ger (L)$ by the specialisation lemma \cite[Corollary~7.8.8]{Cohn} and \cite[Lemma 3.3]{CR}. 

For $N\in\N$ set $w=(u+\h^N b)/(1+\h^N)$. Since $P$ is affine linear and $\h$ is central,
\begin{equation}\label{e:affine}
 (1+\h^N)P(b)^{-1}P(w)=P(b)^{-1}P(u)+\h^N I .
\end{equation}
A square matrix over a skew field has only finitely many central eigenvalues, 
since right eigenvectors for distinct central eigenvalues are right linearly independent. 
The right-hand side of \eqref{e:affine} is thus invertible for almost all $N$.
Hence, we may choose $N$ large enough so that $P(w)$ is invertible and $w_i\in u_i+\h L[\![\h]\!]$ for every $i$.

With the ordinary series product, the substitution $u_{i,\alpha}\mapsto D^\alpha w_i$ embeds $\mathcal J$ into $L[\![\h]\!]$.
Indeed, modulo $\h$, it is the inclusion $\mathcal J\subset L$, 
so every nonzero polynomial in the jet coordinates maps to a unit. 
The substitution commutes with $D_1,D_2$. 
Extending it continuously to Laurent series and fixing $\h$ therefore gives an embedding $\Ger (\mathcal J)\hookrightarrow \Ger (L)$ for the product \eqref{eq:star}. 
This embedding of skew fields carries $P(u)$ to $P(w)$, so $P(u)$ is invertible.

Thus, the evaluation at $u$ embeds $\free$ in $\Ger (\mathcal J)$. 
If all Laurent coefficients of $r(u)$ lie in $\C$, then $r(u)\in\C(\!(\h)\!)$ commutes with the image of $\free$. 
By injectivity, $r$ belongs to the centre of $\free$, which is $\C$ since $m\ge2$ \cite[Corollary 7.9.7]{Cohn}.
\end{proof}

Since the fixed $r$ throughout the paper is nonconstant, $r(u)$ admits the least nonconstant coefficient by Lemma~\ref{lem:faith}. 
Let us write
$$
r(u)=\sum_{j<\nu} c_j\h^j+\rho\h^\nu+O(\h^{\nu+1}),\qquad 
c_j\in\C,\quad \rho\in\mathcal J\setminus\C.
$$
Let $\partial_\xi$ denote partial differentiation in $\mathcal J$ with respect to a jet coordinate $\xi$.
As in Subsection~\ref{sec:diffdiff}, we compute the differential in the division algebra by taking $\varepsilon$ central with $\varepsilon^2=0$. 
For $H=(H_1,\ldots,H_m)\in\mathcal J^m$ we have
$$r(u+\varepsilon H)=r(u)+\varepsilon\,\d_u r[H]$$
in $\Ger (\mathcal J)[\varepsilon]/(\varepsilon^2)$.
The substitution $u_i\mapsto u_i+\varepsilon H_i$ sends each jet coordinate $u_{i,\beta}=D^\beta u_i$ to $u_{i,\beta}+\varepsilon D^\beta H_i$. 
This substitution commutes with $D_1$ and $D_2$ (under the unique extension $D_1\varepsilon=D_2\varepsilon=0$), 
so it respects the product \eqref{eq:star}. 
The coefficients of $r(u)$ below order $\nu$ are scalar, and the ordinary chain rule applied to $\rho$ therefore gives
\begin{equation}\label{eq:variation}
\d_u r[H]
=\hbar^\nu\sum_{i,\beta} 
\partial_{ u_{i,\beta}}\rho \,D^\beta H_i
+O(\hbar^{\nu+1}).
\end{equation}
Note that the sum in \eqref{eq:variation} is finite since $\rho$ depends on only finitely many jet coordinates. 
Furthermore, \eqref{eq:variation} holds for $H$ with coordinates in a differential field extension of $\mathcal J$.

\subsection{Leading coefficients of conormal elements}

The deformed product \eqref{eq:star} admits a cyclicity property (akin to that of the matrix trace) modulo total derivatives. This allows us to obtain the following differential equations for the leading coefficient of a conormal element from the two-sided conormal equations \eqref{eq:intrinsic}.

\begin{lemma}\label{lem:adjoint}
Let $s\in\free$ be a nonzero conormal element for $r$, and let $y\in\mathcal J$ be the leading coefficient of $s(u)$. Then $y$ is algebraic over $\C(\rho)$ and for all $i=1,\dots,m$,
\begin{equation}\label{eq:adjoint}
\sum_\beta(-D)^\beta\bigl(y\,\partial_{u_{i,\beta}}\rho\bigr)=0.
\end{equation}
\end{lemma}

\begin{proof}
Since $s$ is conormal, it belongs to the centraliser of $r$, so $r$ and $s$ are algebraically dependent over $\C$. 
Write $s(u)=\h^\mu y+O(\h^{\mu+1})$. In the deformed algebra $\Ger (\mathcal J)$, subtract the scalar terms of $r(u)$ below
order $\nu$ and divide by $\h^\nu$, and divide $s(u)$ by $\h^\mu$.
These affine changes over the central field $\C(\!(\h)\!)$ preserve algebraic dependence of $r(u)$ and $s(u)$. 
Multiply the resulting bivariate polynomial relation by a power of $\h$ so that its coefficients are in $\C[\![\hbar]\!]$ and at least one is a unit.
Reduction modulo $\hbar$ then gives a nonzero bivariate polynomial over $\C$ vanishing at $(\rho,y)$.
As $\rho$ is transcendental over $\C$, this relation makes $y$ algebraic over $\C(\rho)$.

To deal with the two-sidedness in the conormal equations \eqref{eq:intrinsic}, we shall cyclically permute the factors of a $\star$-product modulo total derivatives.
Fix $1\le i\le m$ and let $v$ be a differential indeterminate over $\mathcal J$, so the symbols $D^\beta v$ are algebraically independent over $\mathcal J$. 
Let $\mathcal V$ be the space of finite sums $\sum_\beta f_\beta D^\beta v$ with $f_\beta\in\mathcal J$.
For $P,Q\in\mathcal V$ we write $P\equiv Q$ if $P-Q\in D_1\mathcal V+D_2\mathcal V$.

The product rule gives $fD_jP\equiv-(D_jf)P$ for $f\in\mathcal J$
and $P\in\mathcal V$. Its repeated application gives the formula
\begin{equation}\label{e:perpartes}
 P=\sum_\beta f_\beta D^\beta v \equiv L (P)v,\qquad
 \text{where}\quad L(P)=\sum_\beta(-D)^\beta f_\beta.
\end{equation}
The operator $L$ vanishes on $D_1\mathcal V+D_2\mathcal V$ because
$$
L \bigl(D_j(fD^\beta v)\bigr) = (-D)^\beta D_jf+(-D)^{\beta+e_j}f=0 .
$$
Thus, $P\equiv0$ implies $L (P)=0$.

For $a\in\mathcal J$ and $b\in\mathcal V$, 
$$(D_1^j a)(D_2^j b)
\equiv (-1)^j aD_1^jD_2^j b
\equiv (D_2^j a)(D_1^j b)
$$
by \eqref{e:perpartes}. 
Let us extend $\equiv$ coefficientwise to Laurent series in $\hbar$.
By \eqref{eq:star}, the preceding identity gives $a\star b\equiv b\star a$ for
Laurent series $a$ and $b$ with coefficients in $\mathcal J$ and $\mathcal V$,
respectively. 
Let the direction $H$ have $v$ in position $i$ and zero elsewhere.
In each summand of $s(u)\star\d_u r[H]$ from \eqref{eq:bimodule}, move the last factor $b_{ij}(u)$ to the front. 
This gives
$$ s(u)\star\d_u r[H] 
\equiv \sum_j (b_{ij}s a_{ij})(u)\star v
=\flip_s(\Delta_i r)(u)\star v=0
$$
by the conormal equations \eqref{eq:intrinsic}. 
Since $s(u)=\h^\mu y+O(\h^{\mu+1})$, substituting \eqref{eq:variation} and taking the coefficient of $\h^{\mu+\nu}$ gives
$$y\sum_\beta 
\partial_{ u_{i,\beta}}\rho \,D^\beta v \equiv 0 .
$$
Applying $L$ (and using $P\equiv0\implies L (P)=0$) gives \eqref{eq:adjoint}.
\end{proof}

The terms of highest derivative order in \eqref{eq:adjoint} determine how $y$ depends on one of the jet coordinates occurring in $\rho$; algebraic dependence on $\rho$ then determines $y$ up to a scalar, as follows.

\begin{lemma}\label{lem:proportional}
The leading coefficients of any two nonzero conormal elements are proportional over $\C$.
\end{lemma}

\begin{proof}
Let $y$ be the leading coefficient of any nonzero conormal element. Let $S$ be the set of jet coordinates occurring in $\rho$.
Since $\mathcal J$ is purely transcendental over $\C(S)$, the latter is relatively algebraically closed in $\mathcal J$. 
As $y$ is algebraic over $\C(\rho)\subseteq\C(S)$ by Lemma~\ref{lem:adjoint}, we have $y\in\C(S)$.

Write $k$ for the largest jet order in $\rho$. 
If $k=0$, then $\partial_{u_i}\rho\ne0$ for some $i$, and \eqref{eq:adjoint} contradicts $y\ne0$.
Thus, $k\ge1$; choose $i$ occurring at order $k$, and the lexicographically greatest $\alpha$ of order $k$ for this $i$ with $\partial_\xi\rho\ne0$, where $\xi=u_{i,\alpha}\in S$. 

Differentiate \eqref{eq:adjoint} with respect to $u_{i,2\alpha}$. 
To reach this coordinate, all $k$ differentiations in $D^\beta$ must act on one coordinate $u_{i,\gamma}$ of order $k$, by maximality of $k$.
Both $\beta$ and $\gamma$ are at most $\alpha$ lexicographically, so $\beta+\gamma=2\alpha$ forces $\beta=\gamma=\alpha$. Hence, we obtain
\begin{equation}\label{eq:ode}
\partial_\xi(y\,\partial_\xi\rho)=0 .
\end{equation}
Now, let $y_1,y_2$ be the leading coefficients of two nonzero conormal elements. 
By \eqref{eq:ode}, the two products $y_1\,\partial_\xi\rho$ and $y_2\,\partial_\xi\rho$ have zero $\xi$-derivative. 
Thus, $y_1/y_2\in\C(S\setminus\{\xi\})$, and is algebraic over $\C(\rho)$. If $y_1/y_2$ were nonconstant, then $\rho$
would be algebraic over $\C(y_1/y_2)$. 
But this is impossible because $\rho$ depends nontrivially on the independent variable $\xi$. Hence, $y_1/y_2\in\C^\times$.
\end{proof}

Lemma~\ref{lem:proportional} compares the leading coefficients of nonzero conormal elements; in order to prove Proposition~\ref{prop:intrinsic}, it remains to compare their Laurent orders. We do so by rescaling the jet coordinates associated with the first derivation.

\begin{proof}[Proof of Proposition~\ref{prop:intrinsic}]
For $\kappa\in\C^\times$, the substitution $u_{i,(a,b)}\mapsto \kappa^a u_{i,(a,b)}$ multiplies the coefficient of $\h^j$ in $s(u)$ by $\kappa^j$, for every $s\in\free$.
Indeed, it fixes $u_1,\ldots,u_m$, scales $D_1$ by $\kappa$ under conjugation and commutes with $D_2$. 
Extending it by $\h\mapsto \kappa^{-1}\h$ therefore gives an automorphism $\varphi_\kappa$ of the deformed algebra $\Ger (\mathcal J)$ that fixes the image of $\free$.

Let $s_1$ and $s_2$ be arbitrary nonzero conormal elements. 
Let $y_i$ and $\mu_i$ be the leading coefficient and the Laurent order of $s_i(u)$, respectively. 
By Lemma~\ref{lem:proportional}, there is $\zeta\in\C^\times$ such that $y_2=\zeta y_1$. 
Since $\varphi_\kappa$  fixes $s_i(u)$, we have $\varphi_\kappa(y_i)=\kappa^{\mu_i}y_i$. 
Since $\varphi_\kappa$ fixes $\zeta$, the relation $y_2=\zeta y_1$ implies $\kappa^{\mu_2}=\kappa^{\mu_1}$ for all $\kappa\in\C^\times$, and so $\mu_1=\mu_2$. 
Thus, nonzero conormal elements have the same Laurent order.
The difference $s_2-\zeta s_1$ is also conormal. Since $y_2=\zeta y_1$, its evaluation at $u$ would have order strictly greater than $\mu_1$ if it were nonzero. Hence, $s_2-\zeta s_1=0$.
\end{proof}

The proof of Theorem~\ref{thm:main} is now concluded: by Propositions~\ref{prop:descend} and~\ref{prop:intrinsic},
$$n-\sd_n(r)=c_n=c\le1$$
for almost all $n$. Thus, $\sd_n(r)$ is
eventually $n$ if $c=0$ and $n-1$ if $c=1$.

\section{Persistent eigenvalue relations}\label{sec:equations}

When $\sd_n(r)=n-1$ for almost all $n$, a single conormal element determines the relation among the eigenvalue differentials in all large sizes. We now use it to recover the algebraic relation among the eigenvalues themselves.

\begin{theorem}\label{thm:classification}
An element $r\in\free\setminus\C$ has a persistent eigenvalue relation if and only if it admits one of the following mutually exclusive descriptions.
\begin{enumerate}
\item There are $s\in\free\setminus\C$ and nonconstant $R,F\in\C(t)$
with $r=R(s)$ such that, for almost all $n$, the generic evaluation of $F(s)$ in size $n$ has trace zero.
\item There are $s\in\free\setminus\C$ and nonconstant $R,F\in\C(t)$
with $r=R(s)$ such that, for almost all $n$, the generic evaluation of $F(s)$ in size $n$ has determinant one.
\item $r$ lies in the image of an embedding $\C(\mathscr E)\hookrightarrow\free$ for some elliptic curve $\mathscr E$.
\end{enumerate}
\end{theorem}

By \cite[Theorem~A]{KV}, $F(s)$ is a sum of additive commutators in $\free$ in (1) and a product of multiplicative commutators in $\free$ in (2). 
For examples of (3) with an arbitrary elliptic curve $\mathscr E$ in Weierstrass form, see \cite[Corollary~5.3]{DV}; the eigenvalue relation in these examples is given by Semaev's summation polynomial \cite[Theorem~1]{Sem}, as observed in \cite[Remark~4.5]{KV}.

Each of the three conditions implies that a relation persists. 
Indeed, in (1) and (2), let $\alpha_1,\ldots,\alpha_n$ be the eigenvalues of $s(\Xi^{(n)})$. 
They satisfy $\sum_i F(\alpha_i)=0$ or $\prod_i F(\alpha_i)=1$, respectively. 
Since $F$ is nonconstant, each equation imposes a nontrivial algebraic relation. 
The $R(\alpha_i)$ are the eigenvalues of $r(\Xi^{(n)})$, so $\sd_n(r)\le n-1$.
In (3), the same bound $\sd_n(r)\le n-1$ follows from \cite[Proposition~5.5]{DV}.

\subsection{The conormal differential}\label{subsec:curve-differential}

For the converse, suppose that $r$ admits a persistent eigenvalue relation.
By Corollary~\ref{cor:curves}, the curve $\mathscr C_r$ has genus zero or one.
In both cases, we first express the relation among the eigenvalue differentials in terms of a single differential on $\mathscr C_r$.

Denote $K=\Cent(r)$. By Propositions~\ref{prop:descend} and~\ref{prop:intrinsic}, the conormal
elements of $r$ form a one-dimensional subspace of $K$. Choose $h$ so that
$$
\C h=\{s\in K:\flip_s(\Delta_i r)=0\text{ for }1\le i\le m\}.
$$
Regard $r$ as a rational function on $\mathscr C_r$. 
We call $\omega=h\,\d r$ the \emph{conormal differential} of $r$, defined up to a nonzero scalar. 
For almost all $n$, label the eigenvalue branches $\lambda_1,\ldots,\lambda_n$ on a Euclidean neighbourhood $\mathscr B$ of a general tuple $X$. 
Let $p_i:\mathscr B\to\mathscr C_r$ assign to each tuple the joint point of its $\lambda_i$-eigenline as in Subsection~\ref{sec:curve}. 
These maps are holomorphic after shrinking $\mathscr B$, since the joint points depend rationally on the tuple and
the labelled roots. In particular, $r\circ p_i=\lambda_i$.

The weight of $h(X)$ on the $i$\textsuperscript{th} eigenline is $h(p_i(X))$. 
If $p_i^*$ denotes the pullback, then \eqref{eq:weights} gives the identity of one-forms
\begin{equation}\label{eq:separated}
\sum_{i=1}^n p_i^*\omega = \sum_{i=1}^n (h\circ p_i)\,\d\lambda_i=0 .
\end{equation}
The differentials satisfying \eqref{eq:separated} for almost all $n$ form precisely the line $\C\omega$. 
Indeed, every meromorphic differential on $\mathscr C_r$ has the form $s\,\d r$ for a unique $s\in K$. 
By \eqref{eq:weights}, the vanishing of its sum of pullbacks means exactly that $s(X)\in N_X$ at a general tuple. 
If this holds for almost all $n$, then $s$ is conormal and hence belongs to $\C h$.

\subsection{Elliptic centralisers}\label{sec:elliptic}

Suppose that $\mathscr C_r$ has genus one.
Choosing an origin makes $\mathscr C_r$ an elliptic curve, so $K=\C(\mathscr C_r)$ gives (3) of Theorem~\ref{thm:classification}.
We show that the conormal differential is regular by considering the sum of the joint points.

Fix a sufficiently large $n$.
At the generic tuple, the Galois group permutes the joint points, so their sum is defined over the field of matrix entries. It gives a rational map from the tuple space to $\mathscr C_r$. 
This map is constant, as in the proof of \cite[Proposition~5.5]{DV}. 
Indeed, its restriction to a general affine line extends to $\mathbb P^1$, and every morphism from $\mathbb P^1$ to a curve of genus one is constant.

Let $\eta$ be a nonzero translation-invariant regular differential on $\mathscr C_r$ \cite[Remark~I.5.3]{SilAdv}. 
Its pullback under addition $+:\mathscr C_r\times \mathscr C_r\to \mathscr C_r$ is the sum of its pullbacks from the two factors. Pulling back along the constant sum of the $p_i$ thus gives $\sum_i p_i^*\eta=0$. 
By the uniqueness in Subsection~\ref{subsec:curve-differential}, $\eta$ spans $\C\omega$.

\subsection{Rational centralisers}

Suppose that $\mathscr C_r$ has genus zero.
Then $\mathscr C_r$ is isomorphic to $\mathbb P^1$, so we can choose a coordinate $s$ with $K=\C(s)$ and write $r=R(s)$ for some $R\in\C(t)$.
We identify $\C(t)$ with $K$ via $t\mapsto s$.
For $F\in\C(t)\setminus\C$, the eigenvalues of $F(s(X))$
are $F(s(p_1)),\ldots,F(s(p_n))$, and consequently,
$$
\sum_i p_i^*(\d F)=\d\tr F(s(X)),
\qquad
\sum_i p_i^*(\d F/F)=\frac{\d\det F(s(X))}{\det F(s(X))}.
$$
Thus, if the conormal differential is exact or logarithmic,
\eqref{eq:separated} gives a constant trace or determinant, respectively. 
We show that, up to a scalar, these are the only possibilities.

\begin{proposition}\label{prop:rational-form}
Up to a nonzero scalar, $\omega$ equals $\d F$ or $\d F/F$ for some $F\in\C(t)\setminus\C$.
\end{proposition}

\begin{proof}
Choose a $\mathbb Z$-basis $\eta_1,\ldots,\eta_\ell$ of the subgroup of $\C$ generated by the residues of $\omega$. 
At each finite pole $a$, write the residue as $\sum_j m_{aj}\eta_j$, and put $F_j(t)=\prod_a(t-a)^{m_{aj}}$. 
Subtracting the combination of logarithmic differentials  $\sum_j\eta_j\,\d F_j/F_j$ from $\omega$ leaves a differential  on $\mathbb{P}^1$ with no residues, therefore equal to $\d F_0$ for some $F_0\in\C(t)$. Hence,
\begin{equation}\label{e:decomp}
\omega=\d F_0+\sum_{j=1}^\ell\eta_j\,\d F_j/F_j .
\end{equation}
Since $\d F_0$ has no residues and the residue matrix $(m_{aj})$ has full column rank, 
the nonzero differentials $\d F_0,\d F_1/F_1,\ldots,\d F_\ell/F_\ell$ are linearly independent.

Fix a large size $n$. Let $U$ be the trace of $F_0(s)$ and $V_j$ the determinant of $F_j(s)$ at the generic tuple. 
These are rational functions of the matrix entries, with $V_j\ne0$. 
Summing the pullbacks of the decomposition \eqref{e:decomp} and using \eqref{eq:separated} gives
$$\d U+\sum_{j=1}^\ell\eta_j\,\d V_j/V_j=0 .$$
Fix all but one matrix entry at general values; taking residues in the remaining entry variable $z$ gives
$$\sum_{j=1}^\ell \eta_j\operatorname{ord}_{z=a} V_j=0\qquad \text{for all }a\in\C.$$
Since the $\eta_j$ are $\mathbb Q$-linearly independent, each $V_j$ has no zeros or poles in $z$. 
As the entry was arbitrary, all $V_j$ are constant, whence $\d U=0$ as well.

It follows that each differential in the decomposition separately has zero sum of pullbacks for almost all $n$. 
By Subsection~\ref{subsec:curve-differential}, each lies in $\C\omega$.
Their linear independence leaves just one nonzero term.
\end{proof}

\subsection{Proofs of Theorem~\ref{thm:classification} and Corollary~\ref{cor:group}}

We use the following observation to normalise the trace, the determinant and the sum of the joint points in the three cases of Theorem~\ref{thm:classification}.
Suppose that a sequence $(b_n)_n$ in an abelian group satisfies $b_{n+k}=b_n+b_k$ for all sufficiently large $n,k$.
Fixing a sufficiently large $k$, we obtain
$$b_n=b_{n(k+1)}-b_{nk}=n(b_{k+1}-b_k).$$
Thus for some fixed $b$ we have $b_n=nb$ for almost all $n$ (or $b_n=b^n$ in multiplicative notation).

\begin{proof}[Conclusion of the proof of Theorem~\ref{thm:classification}]
If $\mathscr C_r$ has genus one, then (3) holds.
If $\mathscr C_r$ has genus zero, then $\omega$ is proportional to $\d F$ or $\d F/F$ by Proposition~\ref{prop:rational-form}.
In the first case, \eqref{eq:separated} says that the trace of $F(s)$ is constant in each sufficiently large size.
By additivity of the trace under direct sums, its value in size $n$ is $nb$ for some fixed $b\in\C$.
Replacing $F$ by $F-b$ gives (1).
In the second case, the determinant of $F(s)$ is constant in each sufficiently large size.
By multiplicativity of the determinant under direct sums, its value is $b^n$ for some fixed $b\in\C^\times$.
Replacing $F$ by $F/b$ gives (2).

The poles of $\omega$ distinguish the three cases.
In (1) and (2), $s$ commutes with $r=R(s)$, so $f=F(s)$ is a nonconstant function on $\mathscr C_r$. 
Differentiating the trace or determinant identity shows that $\omega$ is proportional to $\d f$ or $\d f/f$, respectively. Thus, $\omega$ has a pole of order at least two in (1), and $\omega$ has poles, but all simple, in (2). 
In (3), the embedded elliptic function field is contained in $K$ and induces a finite map from $\mathscr C_r$ to the elliptic curve.
Hence $\mathscr C_r$ has genus one and $\omega$ is regular by Subsection~\ref{sec:elliptic}.
\end{proof}

\begin{proof}[Proof of Corollary~\ref{cor:group}]
For almost all $n$ and a general tuple $X$, let $p_1,\ldots,p_n$ be the joint points corresponding to the eigenvalues $\lambda_1,\ldots,\lambda_n$ of $r(X)$.
In each case of Theorem~\ref{thm:classification}, we can choose a nonconstant rational map $g:\mathscr C_r\dashto\mathscr G$ such that
$$g(p_1)+\cdots+g(p_n)=0_{\mathscr G}.$$

In (1) and (2), take $\mathscr G$ to be $(\C,+)$ or $(\C^\times,\cdot)$, respectively, and let $g=F(s)$. 
In (3), take $\mathscr G=\mathscr C_r$ with the origin chosen in Subsection~\ref{sec:elliptic}. Since the constant sum of the joint points is additive under direct sums of general tuples, the observation at the beginning of this subsection gives
$p_1+\cdots+p_n=nb$ for some fixed $b\in\mathscr G$ and
almost all $n$. We may thus take $g(p)=p-b$.

In all three cases, the finite map $r:\mathscr C_r\to\mathbb P^1$ and the rational map $g$ define a nonconstant $\mathscr G$-valued algebraic function $f=g\circ r^{-1}$.
Since $r(p_i)=\lambda_i$, we may choose $f(\lambda_i)=g(p_i)$, as required.
\end{proof}

\begin{remark}
It is unclear whether the auxiliary function $F$ in
Theorem~\ref{thm:classification} is needed. In fact, it is not needed if $r$ is polynomial; 
see Corollary \ref{cor:polynomial-classification} below. 
Either of the following assertions would eliminate $F$ from (1) and (2) after a change of $s$ and $R$.
\begin{enumerate}[(a)]
\item The conormal differential of $r$ admitting a persistent eigenvalue relation has no zeros.
\item If $\Cent(r)=\C(r)$ and $h$ is a nonzero conormal element for $r$, then $h^{-1}\in\C[r]$.
\end{enumerate}

To see this, restrict to the rational case $K=\C(s)$ of the proof of Theorem \ref{thm:classification}.

Under (a), the poles of $\omega$ have total order two because the canonical divisor of $\mathbb P^1$ has degree $-2$.
In (1), a pole of $F$ of order $k$ gives a pole of $\d F$ of order $k+1$, so $F$ has a single simple pole and is a M\"obius transformation. 
In (2), the poles of $\d F/F$ are simple and occur precisely at the zeros and poles of $F$.
Thus $F$ has one zero and one pole, so it is a power of a M\"obius transformation.
In either case, there is a generator $u$ of $K$ such that $\omega$ is proportional to $\d u$ or $\d u/u$, respectively. 
After translating or rescaling $u$, respectively, its generic evaluations have trace zero or determinant one in all sufficiently large sizes. Writing $r$ in terms of this generator then gives (1) and (2) without $F$.

Now assume (b) holds for every element of $\free$. Write $\omega=h\,\d r=\hat{h}\,\d s$, where $\hat{h}=hR'(s)$ and $r=R(s)$.
Applying the chain rule to \eqref{eq:intrinsic} shows that $\hat{h}$ is conormal for $s$ and $-s^2\hat{h}$ is conormal for $s^{-1}$. 
Since $\Cent(s)=\Cent(s^{-1})=K$, applying (b) to $s$ and $s^{-1}$ gives $\hat{h}^{-1}\in\C[s]$ and $(-s^2\hat{h})^{-1}\in\C[s^{-1}]$.
Hence $\omega=\hat{h}\,\d s=(-s^2\hat{h})\,\d(s^{-1})$ has no zeros in either coordinate chart, and (a) applies.
\end{remark}

\subsection{Noncommutative polynomials}

For a nonconstant noncommutative polynomial $r$, its centraliser has a polynomial generator $s$ such that $r$ is a polynomial in $s$, by \cite[Theorem 5.3]{Bergman} and \cite[Theorem~7.9.8]{Cohn}. We shall show that in
this case, the only possible persistent relation comes from a sum of additive commutators in $\alg$. 
By Theorem~\ref{thm:classification},
it suffices to determine which rational functions of $s$ can have constant trace or determinant.

We shall evaluate $s$ on scalar multiples of a generic tuple; as the leading terms in the resulting expansions involve traces of powers of the highest homogeneous part of $s$, we require the following.

\begin{lemma}\label{lem:polynomial-powers}
Let $0\ne u\in\alg$. For each integer $j\ge2$ or $j\le-1$,
\[
\tr\bigl(u(\Xi^{(n)})^j\bigr)\ne0
\qquad\text{for almost all }n.
\]
\end{lemma}

\begin{proof}
If $u(0)\ne0$, evaluation at the zero tuple suffices; thus assume $u(0)=0$.
For $j\ge2$, take $N=j^\ell$ large enough that $u(\Xi^{(N)})\neq0$. 
Then the reduced trace of $u(\Xi^{(N)})^j$ in $\UD_{m,N}$ is nonzero by \cite[Theorem~1.4]{Rei}.
Over a splitting field, this is the ordinary matrix trace, so $\tr(u(\Xi^{(N)})^j)\ne0$. 
Adjoining a zero block gives nonvanishing in every size $n\ge N$. 

For $j<0$, choose, for almost all $n$, a tuple $X$ of size $n-1$ with $u(X)$ invertible. 
At $X\oplus0$, the adjugate of $u(X)\oplus0$ is $0\oplus\det u(X)$. 
Its $(-j)$\textsuperscript{th} power has nonzero trace. Thus, the numerator in
$$
\tr\big(u(\Xi^{(n)})^j\big) =
 \frac{\tr\Bigl(\big(\operatorname{adj}u(\Xi^{(n)})\big)^{-j}\Bigr)}{\big(\det u(\Xi^{(n)})\big)^{-j}}
$$
is nonzero, and the denominator is nonzero by generic invertibility.
\end{proof}

The exceptional exponent $j=1$ in Lemma~\ref{lem:polynomial-powers}
leaves room for an affine function of $s$ to have constant trace.
We now show that this is the only possibility.

\begin{lemma}\label{lem:polynomial-primitives}
Let $s\in \alg\setminus \C$ and $F\in \C(t)\setminus \C$.
\begin{enumerate}
\item If the trace of $F(s(\Xi^{(n)}))$ is constant in the matrix entries for
arbitrarily large $n$, then $F$ is affine and
$s-s(0)$ is a sum of commutators in $\alg$. 
\item The determinant of $F(s(\Xi^{(n)}))$ is nonconstant in the matrix
entries for almost all $n$.
\end{enumerate}
\end{lemma}

\begin{proof}
Let $u$ be the highest homogeneous part of $s$, of degree $d$, and set $U=u(\Xi^{(n)})$. 
For almost all $n$, $U$ is invertible. We examine $T=s(\tau\Xi^{(n)})$ as $\tau\to\infty$, 
where $T=\tau^dU+O(\tau^{d-1})$. 
In particular, if $J\in\C(t)$ satisfies $J(t)=bt^{-k}+O(t^{-k-1})$ with $k\ge1$ and $b\ne0$, then
\begin{equation}\label{eq:polynomial-infinity}
J(T)=b\tau^{-dk}U^{-k}+O(\tau^{-dk-1}).
\end{equation}

\textup{(1):} Write $F=P+J$, where $P\in\C[t]$ and $J$ vanishes at infinity. 
If $J\ne0$, then $\tr J(T)$ has a nonzero coefficient of $\tau^{-dk}$ for almost all $n$, by \eqref{eq:polynomial-infinity} and Lemma~\ref{lem:polynomial-powers}; 
since $\tr P(T)$ is a polynomial in $\tau$, this excludes constant trace in arbitrarily large sizes.
If $F=P$ has degree $j\ge2$, the coefficient of $\tau^{dj}$ in $\tr F(T)$ is the leading coefficient of $F$ times $\tr(U^j)$, again nonzero for almost all $n$. Hence $F$ is affine, and the rest follows by \cite[Corollary~4.8]{BK}.

\textup{(2):} Write $F(t)=at^e+O(t^{e-1})$, with $a\ne0$ and $e\in\mathbb Z$. 
If $e\ne0$, the leading term of $\det F(T)$ is $a^n(\det U)^e\tau^{dne}$, which has nonzero exponent, and so $\det F(T)$ is nonconstant.
If $e=0$, then $J=F/a-1$ satisfies $J(t)=bt^{-k}+O(t^{-k-1})$ with $k\ge1$ and $b\ne0$. 
Using \eqref{eq:polynomial-infinity} and the linear term of the determinant at the identity gives
$$
a^{-n}\det F(T)
=\det(I+J(T))
=1+b\tau^{-dk}\tr(U^{-k})+O(\tau^{-dk-1}).
$$
By Lemma~\ref{lem:polynomial-powers}, the coefficient of $\tau^{-dk}$ is nonzero for almost all $n$, so $\det F(T)$ is again nonconstant.
\end{proof}

We can now dispense with $F$ altogether for noncommutative polynomials.

\begin{corollary}\label{cor:polynomial-classification}
A nonconstant $r\in \alg$ has a persistent eigenvalue relation if and only if 
$r=R(s)$ for a nonconstant sum $s$ of additive commutators in $\alg$ and a nonconstant $R\in\C[t]$.
\end{corollary}

\begin{proof}
Only the forward implication is nontrivial. 
By \cite[Theorem 5.3]{Bergman} and \cite[Theorem~7.9.8]{Cohn}, 
there is $s\in\alg$ without a constant term such that $\alg\cap\Cent(r)=\C[s]$ and $\Cent(r)=\C(s)$. 
In particular, $r$ is a polynomial in $s$.
If a relation persists, Theorem~\ref{thm:classification} gives a nonconstant element of $\C(s)$ with trace zero or determinant one.
Lemma~\ref{lem:polynomial-primitives} excludes the determinant case and shows that $s$ is a sum of commutators in $\alg$. 
\end{proof}

\section{Components of a general eigenlevel set}\label{sec:bertini}

We now prescribe a single eigenvalue, and study the resulting set of matrix tuples. 
Denote $K=\Cent(r)$. The \emph{eigenlevel set} at $\lambda\in\C$ in size $n$ is
$$\{X\in\dom_n r:\det(\lambda I-r(X))=0\}.$$
If $r$ is a noncomposite noncommutative polynomial, its general eigenlevel set is irreducible in large sizes \cite[Corollary~4.1]{Ber}. 
For rational functions, the centraliser explains how several components can arise.
Recall from Subsection~\ref{sec:curve} that the $\lambda$-eigenline of a general evaluation determines a joint point $p$ on the curve $\mathscr C_r$ with function field $K$. 
For a general $\lambda$, there are $[K:\C(r)]$ points $p$ with $r(p)=\lambda$. 
We shall show that the eigenlevel set at $\lambda$ has just as many irreducible components.

\begin{example}
For $r=x_1^2$ and $\lambda\ne0$, the eigenlevel set at $\lambda$ has
two irreducible components, given by
$$\det(X_1-\sqrt{\lambda}I)=0
\quad\text{and}\quad
\det(X_1+\sqrt{\lambda}I)=0.
$$
Note that $\Cent(r)=\C(x_1)$ has degree two over $\C(r)=\C(x_1^2)$.
\end{example}

To separate the choice of $p$ from that of the matrix tuple, we let $\lambda$ vary. Consider the finite cover
$$\mathscr I_n=\{(X,\lambda)\in\dom_n r\times\A^1: \det(\lambda I-r(X))=0\}$$
of $\dom_n r$ obtained by adjoining one eigenvalue of $r(X)$, and let
$$ \pi_n\colon\mathscr I_n\to\A^1,\qquad (X,\lambda)\mapsto\lambda$$
be the second projection. 
The fibre $\pi_n^{-1}(\lambda)$ is identified with the eigenlevel set at $\lambda$ by $(X,\lambda)\mapsto X$.
For almost all $n$, let $\rho_n\colon\mathscr I_n\dashto\mathscr C_r$ send a general pair $(X,\lambda)$ to the joint point of the $\lambda$-eigenline of $r(X)$, as in Subsection~\ref{sec:curve}.
Thus, $\pi_n=r\circ\rho_n$ as rational maps. The following proposition shows that once the joint point is specified, the matrix tuple can be parametrised birationally by $mn^2-1$ parameters.

\begin{proposition}\label{prop:incidence-birational}
For almost all $n$, there is a birational map
\begin{equation}\label{e:birat}
   \mathscr I_n\longdashto r^{-1}(\A^1)\times\A^{mn^2-1}
\end{equation}
whose first projection is $\rho_n$.
\end{proposition}

\begin{proof}
Fix $s\in K$ with $K=\C(r,s)$, and take $n$ sufficiently large.
By Lemma~\ref{lem:transitive}, the characteristic polynomial of $r(\Xi^{(n)})$ is irreducible over the field of the matrix entries. 
Since this polynomial is monic, $\mathscr I_n$ is irreducible of dimension $mn^2$.

For a general $(X,\lambda)\in\mathscr I_n$, let $v$ be the $\lambda$-eigenvector of $r(X)$ with first coordinate one; its entries are rational in $(X,\lambda)$. 
Write $s(X)v=\mu v$, so $\mu$ is the first coordinate of $s(X)v$. 
The joint point $p=\rho_n(X,\lambda)$ is determined by $(r(p),s(p))=(\lambda,\mu)$. 
Since the generic eigenvalue is nonconstant, $\pi_n$ is dominant, and so is $\rho_n$. 
We shall supplement $p$ with a tuple of vectors $w$ and a selection of entries of $X$; the purpose of $w$ is to make the equations for the remaining entries of $X$ affine linear.

By taking a direct sum of linear representations of $r$ and $s$
\cite[Section~3.1]{CR}, we obtain an affine linear $\ell\times\ell$ pencil
$L$, invertible over $\free$, and a constant column $d$ such that $r$
and $s$ are constant row combinations of the entries of $u=L^{-1}d$
(see also \cite[Theorem~7.1.2 and Section~5.8]{Cohn}).
From $1,u_1,\ldots,u_\ell$ we choose a basis $q_1=1,q_2,\ldots,q_k$ of
their right $K$-span, and write
$$u_i=\sum_{j=1}^k q_j f_{ji},\qquad f_{ji}\in K.$$
Set $w_j=q_j(X)v$ for $1\le j\le k$, and write $w=(w_1,\dots,w_k)$. Then $w_1=v$, and the $w_j$ are linearly independent by Lemma~\ref{lem:wronskian}. 
Let $\mathscr W$ be the open subset of the hyperplane $(w_1)_1=1$ in $(\C^n)^k$ where the $k$ vectors are linearly independent. We obtain a rational map
$$
 \Phi_n\colon\mathscr I_n\longdashto r^{-1}(\A^1)\times\mathscr W,
 \qquad (X,\lambda)\longmapsto (p,w).
$$
Since $\rho_n$ is dominant, so is $\Phi_n$. 
Indeed, if $(p,w)$ is the image of $(X,\lambda)$ and $w'\in\mathscr W$ is arbitrary, then $(p,w')$ is the image of $(PXP^{-1},\lambda)$ where $P\in\mathrm{GL}_n$ sends each $w_j$ to $w'_j$.

Fix a general $(p,w)$ and set $U_i=\sum_j f_{ji}(p)w_j$.
If $\Phi_n(X,\lambda)=(p,w)$, then $\lambda=r(p)$ and
$$u_i(X)v
=\sum_j q_j(X)f_{ji}(X)v
=\sum_j f_{ji}(p)w_j=U_i
$$
by Subsection~\ref{sec:curve}. Since $Lu=d$, the entries of $X$ satisfy the affine linear system
\begin{equation}\label{eq:frame-incidence}
L(X)
\begin{pmatrix} U_1 \\ \vdots \\ U_\ell\end{pmatrix}
=d\otimes v.
\end{equation}
Conversely, suppose that $X$ solves \eqref{eq:frame-incidence}, $L(X)$ is invertible, the evaluations are defined and $r(X)$ has simple spectrum; then, $u_i(X)v=U_i$. 
For $f\in\{r,s\}$, write $f=\sum_i b_i u_i$ with $b_i\in\C$. 
Comparing right $K$-coordinates in $\sum_i b_i u_i=q_1f$ gives $\sum_i b_i f_{ji}=\delta_{1j}f$ for each $j$. Hence,
$$f(X)v=\sum_i b_i U_i=f(p)v.$$
Thus, $v$ spans the $r(p)$-eigenline of $r(X)$ and its joint point is $p$ because  $(r,s):\mathscr C_r\dashto\A^2$ is birational onto its image. 
Moreover, $q_j(X)v=w_j$ for $j>1$ because each such $q_j$ was chosen among the $u_i$. 
Hence, $\Phi_n(X,r(p))=(p,w)$.

Since $\Phi_n$ is dominant, for general $(p,w)$, the open conditions in the converse above hold on a nonempty open subset of the affine solution space of \eqref{eq:frame-incidence}.
Since the coefficients depend rationally on $(p,w)$, Gaussian elimination allows us to take a fixed selection $z(X)$ of $a$
entries of $X$ as free variables and express the remaining entries rationally in $p,w,z(X)$. 
The map
$$
 \mathscr I_n\longdashto r^{-1}(\A^1)\times\mathscr W\times\A^a,
 \qquad (X,\lambda)\longmapsto (p,w,z(X))
$$
is thus birational, with inverse $(p,w,z)\mapsto(X,r(p))$, where $X$ is the unique solution of \eqref{eq:frame-incidence} with prescribed free entries $z$.
\end{proof}

To count the components of a general fibre of $\pi_n$, we must check
that each component meets the open set on which \eqref{e:birat} is
an isomorphism.

\begin{theorem}\label{thm:bertini}
For almost all $n$ and then for all but finitely many $\lambda\in\C$, there are $[\Cent(r):\C(r)]$ irreducible components of the eigenlevel set at $\lambda$.
\end{theorem}

\begin{proof}
Fix $n$ as in Proposition~\ref{prop:incidence-birational}, and denote $M=mn^2-1$. 
Since $\pi_n=r\circ\rho_n$, the map \eqref{e:birat} identifies dense open subsets of the two varieties over $\A^1$.
For a general $\lambda$,  the fibre on the product side is $r^{-1}(\lambda)\times\A^M$, a disjoint union of $[K:\C(r)]$ copies of $\A^M$. 
On the other side, every component of $\pi_n^{-1}(\lambda)$ has dimension $M$, since the eigenlevel set is a hypersurface in $\dom_n r$.

On either side of \eqref{e:birat}, the complement of the chosen open subset has dimension at most $M$. Consequently, any irreducible component of a fibre contained in this complement must itself be an irreducible component of the complement.
This can occur for only finitely many $\lambda$.
Thus, for general $\lambda$, the open subsets meet every irreducible component of the respective fibres densely.
The two fibres therefore have the same number of irreducible components.
\end{proof}

To prove Theorem~\ref{thm:eigenvalue}, we vary the eigenvalue while keeping the affine parameters in \eqref{e:birat} fixed.

\begin{proof}[Proof of Theorem~\ref{thm:eigenvalue}]
Suppose $K=\C(r)$. Then $r$ has degree one and identifies $r^{-1}(\A^1)$ with $\A^1$. Writing $t$ for the coordinate on $\A^1$, we obtain from Proposition~\ref{prop:incidence-birational} the inverse map
$$\A^1\times\A^{mn^2-1}\longdashto\mathscr I_n,\qquad (t,A)\longmapsto (X(t,A),t).$$
Since $r(X)$ has simple spectrum at a general $(X,\lambda)$, so does $r(X(t,A))$ on a nonempty open subset of the domain of this map.
Fix $A\in\A^{mn^2-1}$ such that $\A^1\times\{A\}$ meets this open subset; $X(t,A)$ is then a tuple over $\C(t)$ with the required property.

Conversely, let $X(t)$ be as in \textup{(b)}. Taking a direct sum with a constant tuple of sufficiently large size, we may assume that Proposition~\ref{prop:incidence-birational} applies in size $n$; the eigenvalue $t$ remains simple since the constant block has spectrum in $\C$. 
The pair $(X(t),t)$ defines a point $\xi$ of $\mathscr I_n$ with residue field $\C(t)$.
The defining equation $\chi_X(\lambda)=0$ of $\mathscr I_n$ has $\lambda$-derivative $\chi'_{X(t)}(t)\ne0$ at $\xi$. 
Hence, $\mathscr I_n$ is smooth at $\xi$, and the local ring $\mathcal O_{\mathscr I_n,\xi}$ is integrally closed.

Via $\rho_n^*$, regard $K$ as a subfield of $\C(\mathscr I_n)$.
Since $\pi_n=r\circ\rho_n$, the function $r$ is regular at $\xi$ with residue $t$, so $\C(r)\subseteq\mathcal O_{\mathscr I_n,\xi}$.  Since $K$ is algebraic over $\C(r)$ and $\mathcal O_{\mathscr I_n,\xi}$ is integrally closed, we obtain
$K\subseteq\mathcal O_{\mathscr I_n,\xi}$. 
Evaluation at $\xi$ thus gives an embedding $K\hookrightarrow\C(t)$ whose restriction to $\C(r)$ is already surjective, so $K=\C(r)$.
\end{proof}

\begin{remark}
In view of Theorems \ref{thm:bertini} and \ref{thm:eigenvalue}, it is fitting to describe a procedure for determining $\Cent(r)$ when $r\in\free\setminus\C$.

First, fix $1\le i\le m$ such that $\flip_1(\Delta_i r)\neq 0$ or $\flip_r(\Delta_i r)\neq0$. Such $i$ exists; otherwise, both $1$ and $r$ would be conormal elements for $r$, contradicting Proposition \ref{prop:intrinsic}. 

Second, write $\Delta_ir=\sum_j a_j\otimes b_j$, find a basis $q_1,\dots,q_\ell$ of the right $K$-space $\sum_jb_j K$, and expand $b_j=\sum_{k=1}^\ell q_kf_{kj}$ with $f_{kj}\in K$. 
This can be done without knowing $K$ in advance: $q_1,\dots,q_\ell\in \free$ are right linearly independent over $K$ if and only if 
$$W=\left(\delta^{k-1}(q_j)\right)_{k,j=1,\dots, \ell}$$
is invertible over $\free$, where $\delta(a)=ra-ar$ \cite[Theorem 4.9]{LL}. 
Thus, we pick right $K$-independent $q_1,\dots,q_\ell$ from among the $b_j$ by testing invertibility over $\free$, and the expansion $b_j=\sum_{k=1}^\ell q_kf_{kj}$ is afterwards computed as
$$\begin{pmatrix}
\vdots\\ f_{kj} \\ \vdots
\end{pmatrix}=W^{-1}\begin{pmatrix}
\vdots \\ \delta^{k-1}(b_j) \\ \vdots
\end{pmatrix}.$$

Then, we claim that $K=\sum_{j,k}f_{kj} \, \C(r)$. 
Indeed, applying $\Delta_i$ to $rs=sr$ gives
$$\Delta_i(r)(1\otimes s)+(r\otimes 1)\Delta_i(s)
=\Delta_i(s)(1\otimes r)+(s\otimes 1)\Delta_i(r).$$
After swapping the tensor factors and reducing to $\free\otimes_{\C(r)} \free$, 
$$
\sum_j b_js\otimes_{\C(r)} a_j=\sum_j b_j\otimes_{\C(r)} sa_j.
$$
Note that $\sum_j b_j\otimes_{\C(r)} a_j\neq0$ by the assumption on $i$, so there is a $\C(r)$-linear functional $\phi:\free\to\C(r)$ such that $b\coloneq\sum_jb_j\phi(a_j)\neq0$. 
Then, $bs=\sum_jb_j\phi(sa_j)$ for every $s\in\Cent(r)$; comparing the coefficients of the $q_k$ consequently shows that $s$ is a $\C(r)$-linear combination of the $f_{kj}$.

Lastly, one can then use commutative methods \cite[Theorem 5.5.1]{Her} to realise $K$ as a simple extension of $\C(r)$ and determine its rationality over $\C$.
\end{remark}



\newpage

\begin{thebibliography}{CMMPY24}

\bibitem[Ami66]{Ami}
S.~A. Amitsur:
\emph{Rational identities and applications to algebra and geometry}
J. Algebra 3 (1966), 304--359.

\bibitem[AM15]{AM}
J. Agler, J.~E. McCarthy: 
\emph{Global holomorphic functions in several noncommuting variables},
Canad. J. Math. 67 (2015), 241--285.

\bibitem[ACSY24]{ACSY}
O. Arizmendi, G. C\'ebron, R. Speicher, S. Yin: 
\emph{Universality of free random variables: Atoms for non-commutative rational functions},  Adv. Math. 443 (2024), 109595.

\bibitem[Ber69]{Bergman}
G.~M. Bergman:
\emph{Centralizers in free associative algebras},
Trans. Amer. Math. Soc. 137 (1969), 327--344.

\bibitem[Bor83]{Borel}
A. Borel: 
\emph{On free subgroups of semi-simple groups}, 
Enseign. Math. 29 (1983), 151--164.

\bibitem[BK09]{BK}
M. Bre\v{s}ar, I. Klep:
\emph{Values of noncommutative polynomials, Lie skew-ideals and tracial Nullstellens\"atze},
Math. Res. Lett. 16 (2009), 605--626.

\bibitem[BV25]{BV}
M. Bre\v{s}ar, J. Vol\v{c}i\v{c}:
\emph{Matrix evaluations of noncommutative rational functions and Waring problems},
Selecta Math. (N.S.) 31 (2025), Paper No.~97.

\bibitem[Coh78]{C78}
P.~M. Cohn:
\emph{Centralisateurs dans les corps libres},
in S\'eries formelles en variables non commutatives et applications, ENSTA, Paris, 1978, 45--54.

\bibitem[Coh06]{Cohn}
P.~M. Cohn:
\emph{Free ideal rings and localization in general rings},
New Math. Monogr. 3, Cambridge Univ. Press, Cambridge, 2006.

\bibitem[CR94]{CR}
P.~M. Cohn, C. Reutenauer:
\emph{A normal form in free fields},
Canad. J. Math. 46 (1994), 517--531.

\bibitem[CMMPY24]{Collins}
B. Collins, T. Mai, A. Miyagawa, F. Parraud, S. Yin: 
\emph{Convergence for noncommutative rational functions evaluated in random matrices}, 
Math. Ann. 388 (2024), 543--574.

\bibitem[DV25]{DV}
H. Derksen, J. Vol\v{c}i\v{c}:
\emph{Invariants of finite groups acting on (free) skew fields},
\href{https://arxiv.org/abs/2512.03223}{arXiv:2512.03223} (2025).

\bibitem[FG02]{FG}
K. Fritzsche, H. Grauert:
\emph{From holomorphic functions to complex manifolds},
Grad. Texts in Math. 213, Springer-Verlag, New York, 2002.

\bibitem[Ger66]{Ger}
M. Gerstenhaber:
\emph{On the construction of division rings by the deformation of fields},
Proc. Nat. Acad. Sci. U.S.A. 55 (1966), 690--692.

\bibitem[Hai89]{Haile}
D. Haile:
\emph{A useful proposition for division algebras of small degree},
Proc. Amer. Math. Soc. 106 (1989), 317--319.

\bibitem[Har79]{Harris}
J. Harris:
\emph{Galois groups of enumerative problems},
Duke Math. J. 46 (1979), 685--724.

\bibitem[H77]{Har}
R. Hartshorne:
\emph{Algebraic geometry}, 
Grad. Texts in Math. 52, Springer-Verlag, 
New York-Heidelberg, 1977.

\bibitem[HMS18]{HMS}
J.~W. Helton, T. Mai, R. Speicher: 
\emph{Applications of realizations (aka linearizations) to free probability}, 
J. Funct. Anal. 274 (2018), 1--79.

\bibitem[Her75]{Her}
I.~N. Herstein: 
\emph{Topics in algebra}, 
2\textsuperscript{nd} ed., 
John Wiley \& Sons, New York, NY, 1975.

\bibitem[JMS21]{JMS}
M.~T. Jury, R.~T.~W. Martin, E. Shamovich: 
\emph{Non-commutative rational functions in the full Fock space}, 
Trans. Amer. Math. Soc. 374 (2021), 6727--6749.

\bibitem[JMS23]{JMSClark}
M.~T. Jury, R.~T.~W. Martin, E. Shamovich: 
\emph{Noncommutative rational Clark measures}, 
Can. J. Math. 75 (2023), 1393--1445.

\bibitem[KV09]{KVV09}
D.~S. Kaliuzhnyi-Verbovetskyi, V. Vinnikov:
\emph{Singularities of rational functions and minimal factorizations: the noncommutative and the commutative setting},
Linear Algebra Appl. 430 (2009), 869--889.

\bibitem[KV12]{KVV}
D.~S. Kaliuzhnyi-Verbovetskyi, V. Vinnikov:
\emph{Noncommutative rational functions, their difference-differential calculus and realizations},
Multidimens. Syst. Signal Process. 23 (2012), 49--77.

\bibitem[KV14]{KVVbook}
D.~S. Kaliuzhnyi-Verbovetskyi, V. Vinnikov:
\emph{Foundations of free noncommutative function theory},
Math. Surveys Monogr. 199, Amer. Math. Soc., Providence, RI, 2014.

\bibitem[KMR12]{KMR}
A. Kanel-Belov, S. Malev, L. Rowen:
\emph{The images of non-commutative polynomials evaluated on $2\times2$ matrices},
Proc. Amer. Math. Soc. 140 (2012), 465--478.

\bibitem[KMR16]{KMR3}
A. Kanel-Belov, S. Malev, L. Rowen:
\emph{The images of multilinear polynomials evaluated on $3\times3$ matrices},
Proc. Amer. Math. Soc. 144 (2016), 7--19.

\bibitem[KMRY20]{KMRY}
A. Kanel-Belov, S. Malev, L. Rowen, R. Yavich:
\emph{Evaluations of noncommutative polynomials on algebras: methods and problems, and the L'vov--Kaplansky conjecture},
SIGMA Symmetry Integrability Geom. Methods Appl. 16 (2020), Paper No.~071.

\bibitem[K\v{S}17]{KS}
I. Klep, \v{S}. \v{S}penko: 
\emph{Free function theory through matrix invariants}, 
Canad. J. Math. 69 (2017), 408--433.

\bibitem[KVV20]{KVVlocal}
I. Klep, V. Vinnikov, J. Vol\v{c}i\v{c}:
\emph{Local theory of free noncommutative functions: germs, meromorphic functions and Hermite interpolation},
Trans. Amer. Math. Soc. 373 (2020), 5587--5625.

\bibitem[KV26]{KV}
I. Klep, J. Vol\v{c}i\v{c}:
\emph{Commutators in free skew fields},
\href{https://arxiv.org/abs/2611.13357}{arXiv:2611.13357} (2026).

\bibitem[KS26]{KumarSampat}
P. Kumar, J. Sampat:
\emph{Jordan Jet theory: a spectral language for analytic zero-sets and factorization}, 
\href{https://arxiv.org/abs/2612.07345}{arXiv:2612.07345} (2026).

\bibitem[LL88]{LL}
T.~Y. Lam, A. Leroy:
\emph{Vandermonde and Wronskian matrices over division rings},
J. Algebra 119 (1988), 308--336.

\bibitem[MSY23]{MSY}
T. Mai, R. Speicher, S. Yin: 
\emph{The free field: realization via unbounded operators and Atiyah property}, 
J. Funct. Anal. 285 (2023), 110016.

\bibitem[M85]{ML}
L. Makar-Limanov: 
\emph{Algebraically closed skew fields}, 
J. Algebra 93 (1985), 117--135. 

\bibitem[Rei99]{Rei}
Z. Reichstein:
\emph{On a theorem of Hermite and Joubert},
Canad. J. Math. 51 (1999), 69--95.

\bibitem[RY02]{RY}
Z. Reichstein, B. Youssin:
\emph{Conditions satisfied by characteristic polynomials in fields and division algebras},
J. Pure Appl. Algebra 166 (2002), 165--189.

\bibitem[Row80]{Rowen}
L.~H. Rowen:
\emph{Polynomial identities in ring theory},
Pure Appl. Math. 84, Academic Press, New York, 1980.

\bibitem[RV25]{RVish}
L.~H. Rowen, U. Vishne:
\emph{Makar-Limanov's problem on values of polynomials on matrices},
\href{https://arxiv.org/abs/2510.16825v3}{arXiv:2510.16825}, version~3 (2026).

\bibitem[Sal99]{Sal}
D.~J. Saltman:
\emph{Lectures on division algebras}, 
CBMS Reg. Conf. Ser. Math. 94,
American Mathematical Society, Providence, RI, 1999.

\bibitem[Sch85]{Sch}
A.~H. Schofield:
\emph{Representations of rings over skew fields},
London Math. Soc. Lecture Note Ser. 92, Cambridge Univ. Press, Cambridge, 1985.

\bibitem[Sem04]{Sem}
I. Semaev:
\emph{Summation polynomials and the discrete logarithm problem on elliptic curves},
Cryptology ePrint Archive, Report 2004/031 (2004), \url{https://eprint.iacr.org/2004/031}.

\bibitem[SS25]{SS}
O.~M. Shalit, E. Shamovich:
\emph{A spectral radius for matrices over an operator space}, 
Adv. Math. 479 (2025), 110449.

\bibitem[Sil94]{SilAdv}
J.~H. Silverman:
\emph{Advanced topics in the arithmetic of elliptic curves},
Grad. Texts in Math. 151, Springer-Verlag, New York, 1994.

\bibitem[\v{S}pe13]{Spenko}
\v{S}. \v{S}penko:
\emph{On the image of a noncommutative polynomial},
J. Algebra 377 (2013), 298--311.

\bibitem[Tay73]{Tay}
J.~L. Taylor: 
\emph{Functions of several noncommuting variables}, 
Bull. Amer. Math. Soc. 79 (1973), 1--34.

\bibitem[Vit26\textsuperscript{1}]{Vitas}
D. Vitas: 
\emph{The L'vov–Kaplansky conjecture for polynomials of degree three}, 
Linear Algebra Appl. 733 (2026), 205--232.

\bibitem[Vit26\textsuperscript{2}]{Vitas2}
D. Vitas:
\emph{Asymptotic L'vov-Kaplansky conjecture},
\href{https://arxiv.org/abs/2612.07291}{arXiv:2612.07291} (2026).

\bibitem[Voi91]{Voi}
D. Voiculescu:
\emph{Limit laws for random matrices and free products},
Invent. Math. 104 (1991), 201--220.

\bibitem[Vol20]{Ber}
J. Vol\v{c}i\v{c}:
\emph{Free Bertini's theorem and applications},
Proc. Amer. Math. Soc. 148 (2020), 3661--3671.

\bibitem[YSY26]{YSY}
S. Yan, H. Shen, J. Yang: 
\emph{On the asymptotic Makar-Limanov rank conjecture}, 
\href{https://arxiv.org/abs/2610.06800v2}{arXiv:2610.06800} (2026).

\end{thebibliography}
\end{document}